\documentclass[10pt,reqno]{amsart}

\usepackage{srcltx}
\usepackage{amsmath,amssymb,mathtools,amsfonts,amscd,cases,xcolor} \usepackage{hyperref}
\usepackage[capitalise]{cleveref}

\usepackage[top=2.7cm,bottom=2.7cm,left=2.5cm,
right=2.5cm]{geometry} \usepackage{mathrsfs} \usepackage{graphicx} \usepackage{upref}
\usepackage{dsfont}
\usepackage[utf8]{inputenc}
\usepackage{comment}

\usepackage[sort,nocompress]{cite}

\hypersetup{linkcolor=blue, colorlinks=true,citecolor = red}

\newtheorem{theorem}{Theorem}[section] 
\newtheorem{proposition}[theorem]{Proposition}
 \newtheorem{cor}[theorem]{Corollary} \newtheorem{remark}[theorem]{Remark} \newtheorem{defin}[theorem]{Definition}

\theoremstyle{definition}
 
\theoremstyle{remark}
\numberwithin{equation}{section}

\DeclareMathOperator*{\esssup}{ess\,sup}
 \newcommand{\mc}{\mathcal} \renewcommand{\leq}{\leqslant} \renewcommand{\geq}{\geqslant}

\newcommand{\F} {\mathcal{F}}
\renewcommand{\S} {\mathcal{S}}

\renewcommand{\d}{{\rm d} }

\newcommand{\R}{{\mathbb R}}

\newcommand{\veps}{\varepsilon}
\newcommand{\Q}{\mathbb{Q}}
\DeclareMathOperator{\ess}{\textnormal{ess}}
\DeclareMathOperator{\res}{\textnormal{res}}

\begin{document}

\title[Singular limit of fluid-rigid body interaction system]{Convergence to Euler Flow for a Compressible Fluid Coupled to a Rigid Body with Navier-Slip condition}

\date{\today}

\author[K. Bhandari]{Kuntal Bhandari} \address{Institute of Mathematics, Czech Academy of Sciences, \v{Z}itn\'{a} 25, 11567 Praha 1, Czech Republic} \email{bhandari@math.cas.cz}

\author[\v{S}. Ne\v{c}asov\'{a}]{\v{S}\'{a}rka  Ne\v{c}asov\'{a}} \address{Institute of Mathematics, Czech Academy of Sciences, \v Zitn\' a 25, 11567 Praha 1, Czech Republic} \email{matus@math.cas.cz}
 
\author[A. Roy]{Arnab Roy}
\address{BCAM, Basque Center for Applied Mathematics, Mazarredo 14, E48009 Bilbao, Bizkaia, Spain}
\address{IKERBASQUE, Basque Foundation for Science, 
Plaza Euskadi 5, 48009 Bilbao, Bizkaia, Spain}
 \email{aroy@bcamath.org}

\begin{abstract}
The aim of this work is to study the low Mach number and vanishing viscosity limits of the three-dimensional compressible 
Navier-Stokes equations coupled to the motion of a rigid body. The fluid satisfies the Navier-slip boundary condition on the body surface, while the rigid body evolves according to Newton's laws driven by the fluid stresses. Using the unique local strong solution of the corresponding incompressible Euler-rigid body system as the reference state, we prove that every finite-energy weak solution of the compressible Navier-Stokes-rigid body system converges to the Euler solution as both the Mach number and the viscosity vanish simultaneously under assumption of  well prepared data. The proof is  based  on  the relative entropy method and weak-strong uniqueness principle  yielding convergence in the simultaneous incompressible and inviscid  limits. 
\end{abstract}

\maketitle


\vspace{.2cm} 


\tableofcontents


\section{Introduction}

The interaction between viscous compressible fluids and moving rigid bodies is a fundamental problem in continuum mechanics. It provides a mathematical description of numerous physical phenomena involving immersed objects, ranging from the motion of particles in gases to engineering applications involving moving mechanical components. Besides its intrinsic interest as a nonlinear free-boundary problem, the system also serves as a natural framework for studying singular limits in which both the fluid dynamics and the interaction mechanism undergo qualitative changes.
Among these asymptotic regimes, the simultaneous low Mach number and vanishing viscosity limit presents an interesting regime to analyse. Physically, the Mach number measures the ratio between the characteristic fluid velocity and the speed of sound, while the viscosity characterizes dissipative effects. When both parameters vanish, one expects the dynamics of a compressible viscous fluid to converge toward those of an incompressible inviscid flow. For fluids in fixed domains, this limit has generated an extensive mathematical literature over the past three decades, revealing a delicate interplay between acoustic oscillations, nonlinear transport, and boundary layer formation \cite{KM1,MAS5, MAS1,MR277929, Kato-zero-viscosity}.

The presence of a moving rigid body fundamentally changes this picture. The fluid occupies a time-dependent domain whose evolution is coupled with Newton's laws through the hydrodynamic forces exerted on the body. Consequently, the singular limit is no longer a purely fluid mechanical problem but rather a fully coupled fluid-structure interaction problem. Therefore,   
understanding whether the classical incompressible Euler-rigid body model indeed emerges from the compressible Navier-Stokes equations  constitutes a natural and mathematically challenging question. In the present work,  we establish the simultaneous low Mach number and vanishing viscosity limits for the compressible fluid-rigid body interaction problem with Navier-slip condition on the fluid-rigid body interface.


The mathematical study  of the system describing the motion of a rigid body in a viscous incompressible fluid is now-a-days well-developed. Works based on the existence of weak solutions up to a collision  can be found in several papers such as \cite{CoJoTu99,DeEs99,GLSE,HOST,SER3}. Later, the possibility of collisions in the case of a weak solution was investigated for instance in  \cite{F3,DEES2,SaStTu02, CN}.

Concerning the compressible case with rigid structure only a  few results are available. The existence of strong solutions in the $L^2$-framework for small data up to a collision was shown in \cite{BG} by  Boulakia and Guerrero.  The existence of strong solutions in the  $L^p$ setting based on $\mathcal{R}$-bounded operators was established by Hieber and Murata 
\cite{HiMu15}.  In a related stabilization problem, Roy and Takahashi \cite{roy2019stabilization} obtained global strong
solution for small initial data and asymptotic stabilization of a rigid ball under a feedback force acting on
the body. {
The Navier-slip boundary condition has also been considered
in the context of self-propelled motion of rigid bodies.
In particular, the global existence of weak solutions for
a self-propelled rigid body immersed in a density-dependent
incompressible viscous fluid was established in \cite{NRRS2021}.
More recently, the steady self-propelled motion of a rigid body
under nonhomogeneous Navier-slip boundary conditions was
investigated in \cite{NRS2025}.
}

The existence of a  weak solution under no-slip  boundary conditions,  up to a collision but without smallness assumptions, was proved  by Desjardins and Esteban \cite{DEES2}. Generalization of this result allowing collisions was established by Feireisl \cite{Feireisl-compressible-Rigid}.  
The weak-strong uniqueness of a compressible fluid with a rigid body can be found in  \cite{ KrNePi20}. Existence of weak solutions in the case of the Navier boundary conditions  was established in \cite{Rmas-Roy-Necasova}. {
The case of several rigid bodies immersed in a compressible
fluid was subsequently investigated in \cite{NRRS2022},
where Navier-slip boundary conditions were imposed at the
fluid--solid interfaces and the no-slip boundary condition
on the boundary of the container.
}  The case with inflow-outflow boundary conditions was studied in \cite{ANR} { and the corresponding  weak-strong uniqueness was investigated in \cite{NR}}.  Moreover, the existence of weak solutions for a compressible fluid  around a  rotating body is investigated in \cite{KNN} { (in the context of an  exterior domain problem under the assumption of given rotation and far field condition for the velocity parallel to the rotation).}


Parallel to these advances, the corresponding inviscid problem has also been studied. Local existence and uniqueness of sufficiently regular solutions to the incompressible 
Euler-rigid body system were established in \cite{Tucsnak-JFA,Wang-Zang}. These solutions provide the reference dynamics for the singular limit considered here. {
In the framework of measure-valued solutions, the authors in 
\cite{CKNRT2021} established an existence result for the
incompressible Euler--rigid body system by means of the
vanishing viscosity limit. Moreover, they proved a weak--strong
uniqueness principle, showing that a measure-valued solution
coincides with the strong solution emanating from the same
initial data throughout its lifespan.
}

The mathematical study of the low Mach number limit for systems of equations describing a motion of fluids goes back to the seminal work of Klainerman and Majda \cite{KM1}.  For viscous compressible flows, Desjardins and Grenier \cite{DesGre} studied the limit in the whole space, while Desjardins, Grenier, Lions and Masmoudi \cite{DGLM} treated bounded domains with Dirichlet boundary conditions. Broader accounts of incompressible limits and the methods used to study them can be found in \cite{Gallag,SCH2,MAS1,FN}. Recently, Eiter, Nečasová and Oschmann \cite{ENO} established weak-strong uniqueness and justified the low Mach number limit for exterior flows around a rotating body. In their case,  the viscosity remains positive and the limiting equations are the incompressible Navier-Stokes system.

The simultaneous incompressible and inviscid limit has been investigated for several fluid models. Masmoudi \cite{MAS5} established convergence from the isentropic compressible Navier-Stokes system to the incompressible Euler equations as the Mach number and viscosity tend to zero. For 
heat-conducting fluids, Feireisl and Novotný \cite{Feireisl-Novotny-INVISCID} studied the full Navier-Stokes-Fourier system in a regime of small Mach number and large Reynolds and Péclet numbers, identifying the Euler-Boussinesq system as the limit. Moreover, inviscid incompressible limits on expanding domains were considered by Feireisl, Nečasová and Sun \cite{Eduard-Sarka-Sun}.

For the vanishing viscosity limit in the presence of a  no-slip boundary, Kato \cite{Kato-zero-viscosity} identified the decisive role of dissipation near the boundary. Assuming convergence of the initial data and the existence of a smooth incompressible Euler solution, convergence in the energy norm is equivalent to the vanishing of viscous dissipation in a boundary layer whose thickness is proportional to the viscosity. Sueur \cite{MR2993933} extended this criterion to an incompressible fluid coupled to a freely moving rigid body, obtaining convergence of both the fluid and body velocities. The simultaneous low Mach number  and inviscid limit in  case of compressible fluid interacting with a freely moving rigid body with no-slip interface condition  has been recently investigated in \cite{Bhandari-Necasova-Roy-2026boundarylayer} by the authors of the current  work,  using the relative energy framework developed by Feireisl his co-authors \cite{FeNoSun,FeJiNo},  and introducing a Kato-type fake layer near the fluid-rigid body interface. 
For compressible fluids in a fixed bounded domain, Sueur \cite{Sueur-compressible-inviscid} established a sufficient condition for the inviscid limit under no-slip and Navier-slip boundary conditions, also by using the relative energy method.    Furthermore, it is worth mentioning that  for the compressible fluids with   density dependent viscosities, the singular limit problems have been studied in \cite{Matteo-JDE,Matteo-JMFM}.

{ For many years, the no-slip boundary
condition
were the most widely used given its success in reproducing the
standard velocity profiles for incompressible/compressible viscous fluids.
Although the no-slip hypothesis seems to be in good agreement with
experiments, it leads to certain rather surprising paradox. As we have already mentioned, the
most striking one being the absence of collisions of rigid objects
immersed in a linearly viscous fluid \cite{HES,HIL}.}

The Navier boundary  condition characterizes 
that the fluid slips with some friction on the boundary 
{ 
and are
likely to provide a physically acceptable solution at least to some
of the paradoxical phenomena resulting from the no-slip boundary
condition, see, e.g.,  Moffat \cite{MOF}. 
Mathematically, the behavior of the tangential component  of the velocity on the boundary  is a
delicate issue.}

In the present work,  we prove that if the friction is not
too large with respect to the viscosity of the fluid, then the solutions of the compressible Navier-Stokes-rigid body interaction system 
converge to the strong solution  of the incompressible  Euler equation-rigid body interaction system  in the low Mach number and inviscid limits.  In particular,  
we consider families of finite-energy weak solutions whose initial relative energy with respect
to a strong solution to the  incompressible 
Euler-rigid body system  tends to zero. We prove convergence in relative energy as
the Mach number and viscosity vanish simultaneously on every time interval on which the limiting solution
remains regular. The proof is organized around a relative energy estimate for the complete fluid-body system (similar to the work of \cite{Bhandari-Necasova-Roy-2026boundarylayer}). We work 
in coordinates attached to the body places the viscous and inviscid problems on a common fixed exterior
domain. The central analytical
task is to estimate the resulting correction terms together with the contributions of compressible transport
and body motion, so that the fluid and solid errors are controlled within the same inequality. Subsequently, we prove that, for initial data
with vanishing relative energy,  the relative energy at any time vanishes as the Mach number and viscosity tend to zero simultaneously.

The  paper is organized as follows. Section \ref{Sec-Problem} describes the coupled fluid-rigid body system. In Section \ref{Sec-Reformulation},
we reformulate the viscous and inviscid problems in coordinates attached to the body and state the main 
convergence result. Finally, in Section \ref{Sec-Main-Proof}, we describe   the  proof of the main
theorem of this work.

\section{Problem setting}\label{Sec-Problem}

Let  $\S(t)\subset
\R^3$ be a closed, bounded domain occupied by a rigid body immersed in some  viscous compressible fluid. Accordingly, the fluid domain is denoted by $\F(t)=\R^3\setminus \overline{\S(t)
}$ at a time moment $t\in \R^{+}.$ The initial domain of the rigid body is denoted by $\mc{S}_0$ and is assumed to have a smooth boundary. Correspondingly, $\mc{F}_0 =\mathbb{R}^{3} \setminus \mc{S}_0$ is  the initial fluid domain. The interface between the body and the fluid is denoted
by $\partial \mathcal{S}(t)$. For $T > 0$  we introduce the following notations for the space--time domains
\begin{equation*}
\begin{array}{l}
{Q}_{\mathcal{F}}= \bigcup_{t\in (0,T)} \{t\} \times \mathcal{F}(t),
\quad 
{Q}_{\mathcal{S}}=\bigcup_{t\in (0,T)} \{t\} \times \mathcal{S}(t) , 
\quad 
{Q}_{\partial \mathcal{S}}=\bigcup_{t\in (0,T)} \{t\} \times \partial\mathcal{S}(t) .
\end{array}
\end{equation*}%


The system of  rigid body moving in a fluid is in the first instance a moving domain problem in an inertial frame in which the velocity of the rigid body is described by
\begin{equation} \label{def-U_S} 
U_{\mc{S}}(t,x)= h'(t)+  \Omega(t) \times (x-h(t)) \ \  \text{for} \ \ (t,x) \in Q_{\mc S}. 
\end{equation} 
Here, $h'(t)$ is the linear velocity of the centre of mass $h(t)$ and $ \Omega(t)$ is the angular velocity of the body. 
The solid domain at time $t$ in the same inertial frame is given by
$$\mc{S}(t)= \left\{h(t)+ \mathbb Q(t)y \mid y\in \mc{S}_{0}\right\}, $$ where $\Q(t) \in SO(3)$ is associated to the rotation of the rigid body such that $\Q'  = \Omega \times \Q , \ \ \Q(0) = \mathbb{I}$.


Let $\varrho_{\F}$, $U_{\F}$ and $P(\varrho_{\F})$ be the density, velocity and pressure of the scaled viscous compressible  fluid, respectively, which satisfy 
\begin{align} 
\frac{\partial \varrho_{\F}}{\partial t} + \operatorname{div}\,(\varrho_\F U_{\F}) &=0, \ \ 
\varrho_{\F}(x) \geq 0  \quad \mbox{ in } Q_{\mc F} ,  \label{mass:fluid} \\ 
\frac{\partial }{\partial t}(\varrho_\F U_{\F}) + \operatorname{div}\left(\varrho_\F U_{\F}
\otimes U_{\F}\right) + \frac{1}{\varepsilon^2}\nabla P(\varrho_{\F}) &= \nu\operatorname{div}(\Sigma(U_{\F})) \quad  \ \mbox{ in } Q_{\mathcal{F}}.
\label{momentum:fluid}
\end{align}
Here $\varepsilon$, $\nu$ are respectively the Mach number and inverse of Reynolds number, and the viscous stress tensor is defined by  
$$\Sigma (U_{\F}) = \mu\left(\nabla U_{\F} + \nabla^\top U_{\F} - \frac{2}{3}\operatorname{div}U_{\mc F}\mathbb{I}\right) + \eta\operatorname{div}U_{\F}\mathbb{I},$$
where $\mu>0$,  $\eta \geq 0$ are two viscosity coefficients. 
We assume that the flow is in the barotropic regime and we focus on the isentropic case where the relation between $P(\varrho_\F)$ and $\rho_\F$ is given by the constitutive law:
\begin{equation}\label{P-form}
P(\varrho_\F)=a\varrho^{\gamma}_{\F},\mathrm{\, with \,}\ a>0 \ \mathrm{ and \ the\ adiabatic\ constant \ }\gamma>3/2.
\end{equation}
Let $\varrho_{\mc{S}}$ denote the density of the rigid body. Then $\displaystyle m = \int_{\mc{S}(t)} \varrho_{\mc{S}}(t,x) \, dx$ is its total mass, which is constant in time and does not change under the coordinate transformation below. Further, 
the moment of inertia $J(t)$ is defined by
$$J(t) =  \int\limits_{\mc{S}(t)} \varrho_{\mc{S}}(t,x) 
 \Big(|x-h(t)|^2\mathbb{I} - (x-h(t))\otimes (x-h(t))\Big)\, dx. $$
The ordinary differential equations modeling the dynamics of the rigid body then read as 
\begin{align} 
mh''&= -\int\limits_{\partial \mc{S}(t)} \left(\nu\Sigma (U_\F)- \frac{1}{\veps^2} P(\varrho_\F)\mathbb{I} \right) N\, d\Gamma ,\label{body1}
\\ 
(J{\Omega})' &= -\int\limits_{\partial \mc{S}(t)} (x-h) \times \left(\nu\Sigma (U_\F)- \frac{1}{\veps^2}P(\varrho_\F)\mathbb{I} \right) N\, d\Gamma,\label{body-2}
\end{align} 
where $N$ is the unit outward normal to the boundary of $\mathcal{F}(t)$, i.e., directed towards $\mathcal{S}(t)$. We consider $J(0)=J_0$
and it satisfies the following relation $J=\Q J_0 \Q^T.$ 
We further assume that the density and the velocity of the fluid satisfy:
\begin{equation}\label{13:10}
\varrho_\F(t,x)\rightarrow 1,\quad U_\F(t,x) \rightarrow 0 \,  \mbox{ as } \,  |x| \rightarrow \infty .
\end{equation}
The initial conditions are given by \begin{equation}\label{initialcond} 
\begin{aligned}
&\varrho_\F(0,x)=\rho_{0,\F} \geq 0 ,  \ \,   \varrho_\F U_\F(0,x)=q_{0,\F} \,  \text{ in } \mc{F}_0,  \\
&h(0)=0, \ \  h'(0)=\ell_{0}, \ \ {\Omega}(0)= \omega_{0}. 
\end{aligned}
\end{equation}
Finally, 
we consider the Navier-slip boundary condition on the  fluid-rigid  interface,
namely  
\begin{align}\label{b.c-1}
U_\F \cdot N = U_{\mc S}\cdot N , \ \ \ (\nu \Sigma(U_\F) N )\times N = -\alpha(U_\F-U_{\mc S}) \times N \ \  \text{ on } Q_{\partial \mc S},
\end{align}
with friction coefficient $\alpha \geq 0$. 

We want to investigate the issue of the incompressible inviscid limit of the system \eqref{mass:fluid}--\eqref{b.c-1}, that is, when $\veps \to 0$ and $\nu \to 0$. For the limiting system, let us denote by $\mathcal{S}^E(t)\subset
\R^3$, the domain occupied by the rigid body  and   $\mathcal{F}^E(t)=\R^3\setminus \overline{\mathcal{S}^E(t)
}$, the domain filled with the fluid at a time moment $t\in \R^{+}.$ The interface in this case is denoted by $\partial \mc{S}^E(t)$.   We assume that the initial
position  of the rigid body, denoted by $\mc{S}^E(0)$,   is the same as the  former system, i.e.,  $\mathcal{S}^E(0)=\mc{S}_0$. 
Accordingly, the initial fluid domain is  
$\mathcal{F}^E(0):=\mc{F}_0$.
For $T> 0$, we now introduce the following notations for the space--time domains: 
\begin{equation*}
\begin{array}{l}
{Q}_{\mathcal{F}}^E= \bigcup_{t\in (0,T)} \{t\} \times \mathcal{F}^E(t),
\quad 
{Q}_{\mathcal{S}}^E=\bigcup_{t\in (0,T)} \{t\} \times \mathcal{S}^E(t),
\quad 
{Q}_{\partial \mathcal{S}}^E=\bigcup_{t\in (0,T)} \{t\} \times \partial\mathcal{S}^E(t) . 
\end{array}
\end{equation*} 
When $\varepsilon\rightarrow 0$ and $\nu \rightarrow 0$, we anticipate that formally the system \eqref{mass:fluid}--\eqref{b.c-1} degenerates into the following target system:
\begin{align}   
\frac{\partial}{\partial t} U^E_\F  + \operatorname{div}\left(U^{E}_\F
\otimes U^{E}_\F\right) + \nabla P^{E} &= 0 \quad \mbox{ in } Q^E_{\mc F}, 
\label{momentum:fluidE} \\
\operatorname{div}\,U^{E}_\F &=0  \quad \mbox{ in } Q^E_{\mc F} , 
\label{mass:fluidE}
\end{align}
with the interface condition 
\begin{align} 
U^{E}_\F\cdot N^E  = U^{E}_{\mc{S}}\cdot N^E  \quad \mbox{ on } Q_{\partial \mc{S}}^{E} , 
\label{b.c-1E}
\end{align}
the dynamics of the rigid body:
\begin{align} m(h^{E})''&= \int\limits_{\partial \mc{S}^{E}(t)} P^{E} N^E\, d\Gamma ,\label{body1E}
\\ 
(J^{E}{\Omega}^{E})' &= \int\limits_{\partial \mc{S}^{E}(t)} (x-h^{E}) \times P^{E} N^E \, d\Gamma  ,\label{body-2E}
\end{align} 
and the initial conditions 
\begin{equation}\label{initialcondE} 
 U^{E}_\F(0,\cdot)=U^{E}_{0,\F}  , \ \,  h^{E}(0)=0, \ \,  (h^{E})'(0)=\ell_{0}^{E}, \ \, {\Omega}^{E}(0)=\omega^{E}_{0}. 
\end{equation}
In the above set of equations, the velocity of the rigid body is given by 
\begin{equation*}
U^{E}_{\mc{S}}(t,x)= (h^{E})'(t) + {\Omega}^{E}(t) \times (x-h^{E}(t)) , 
\end{equation*}
where $(h^E)'(t)$ is the linear velocity of the centre of mass $h^E(t)$ and $\Omega^E(t)$ is the angular velocity of the body. 
The solid domain at time $t$  then reads as 
$\mc{S}^{E}(t)= \left\{h^{E}(t)+ \Q^{E}(t)y \mid y\in \mc{S}_{0}\right\}$,
where the rotational matrix $\Q^{E}$ satisfies 
$(\Q^{E})'= {\Omega}^{E} \times \Q^{E}, \quad \Q^{E}(0)=\mathbb{I}$.
Finally,  $J^E(0)=J_0$ and  $J^{E}$ is given by $J^{E}= {\Q}^{E}J_0 (\Q^{E})^{\top}$. 

\section{Reformulation and main result}\label{Sec-Reformulation}

 In this section, we rewrite the systems \eqref{mass:fluid}--\eqref{b.c-1} and \eqref{momentum:fluidE}--\eqref{initialcondE} in a fixed domain and analyse the existence results of such transformed systems.\footnote{More details about the global transformation can be found for instance in \cite{Book-Sarka-et-al,Galdi-book-chapter}.} Then, we write the main result of our work.

 \subsection{Case of the Navier--Stokes equations}   
 We apply a global change of variables that transforms the system in such a way that it is formulated in a frame which is attached to the rigid body. At time $t=0$, the two frames are assumed to coincide with $h(0) =0$. Hence the transformed system is posed on the fixed domain  $(0,T)\times\mc{F}_{0}$ via the following change of variables: 
\begin{equation*}
u_\F(t,y) =\Q(t)^{\top}U_\F(t, \Q(t)y+h(t)), \quad \rho_\F(y,t)=\varrho_\F(t, \Q(t)y+h(t)).
\end{equation*}
By \eqref{def-U_S}
and the extension of $U_{\mc{S}}$ to the whole space, we have that 
\begin{equation*} 
u_{\mc{S}}(t,y) = \Q(t)^\top U_{\mc{S}}(t,\Q(t)y + h(t))  =  \ell(t) + \omega(t) \times y, \quad  (t,y)\in  (0,T) \times \mathbb R^3,
\end{equation*} 
where $\ell(t) = \Q(t)^{\top}h'(t)$ is the transformed linear velocity and $\omega(t)=\Q(t)^{\top}{\Omega}(t)$ the transformed angular velocity of the rigid body. 
Equations \eqref{mass:fluid}--\eqref{initialcond} can be rewritten in the fixed domain as 
\begin{align} 
\frac{\partial\rho_\F}{\partial t} + \operatorname{div}\,(\rho_\F (u_\F-u_{\mc{S}})) &=0, \ \,  \rho_\F(y) \geq 0 \quad \mbox{ in } (0,T)\times  \mc{F}_0 , \label{chg of var mass:fluid} \\ \frac{\partial }{\partial t}(\rho_\F u_\F) + \operatorname{div}\left[\rho_\F(u_\F-u_{\mc{S}})\otimes u_\F\right] + \rho_\F \omega \times u_\F +\frac{1}{\varepsilon^2} \nabla p(\rho_\F) &= \nu\operatorname{div}(\sigma(u_\F)) \quad \ \mbox{ in } (0,T)\times  \mc{F}_0 , \label{chg of var momentum:fluid} 
\end{align} 
\begin{align} 
m\ell'&= -\int\limits_{\partial \mc{S}_{0}} \left(\nu\sigma (u_\F)-
\frac{1}{\varepsilon^2} p(\rho_\F)\mathbb{I}\right) n\, d\Gamma + { m \ell \times \omega}, \label{chg of var linear momentum:body}\\ 
J_{0}\omega' &= -\int\limits_{\partial \mc{S}_{0}} y \times \left(\nu\sigma (u_\F)- \frac{1}{\varepsilon^2}p(\rho_\F)\mathbb{I}\right) n\, d\Gamma  + J_{0}\omega \times \omega, \label{chg of var angular momentum:body} 
\end{align} 
with the initial conditions
\begin{equation}
\begin{aligned}\label{chg of var initial cond} 
&\rho_\F(0,y)=\rho_{0,\F}  \geq 0,\  \, \rho_\F u_\F(0,y)=q_{0,\F} \ \, \text{in }\, \mc F_0, 
\\
&h(0)=0,\ \, \ell(0)=\ell_{0},\ \, \omega(0)=\omega_{0}, 
\end{aligned}
\end{equation} 
where $n(t,y) = \Q(t)^\top N(\Q(t)y + h(t))$ for $(t,y) \in (0,T)\times \partial \mc{S}_0$ denoting the inward pointing normal to $\partial \mc{S}_0$ and

$$ \sigma (u_\F) = \mu\left(\nabla u_\F + \nabla^\top u_\F  - \frac{2}{3}\operatorname{div}u_\F \mathbb{I}\right) + \eta\operatorname{div}u_\F\mathbb{I}.$$
It follows from relation \eqref{P-form} that $p(\rho_\F)$ is given by:
\begin{equation}\label{P-form-new}
p(\rho_\F)=a\rho^{\gamma}_\F ,\mathrm{\, with \,}\ a>0 \ \mathrm{ and \ the \ adiabatic \ constant \ }\gamma>3/2.
\end{equation}
 It follows from \eqref{13:10} that $(\rho_\F, u_\F)$ satisfies
$\rho_\F(t, y)\rightarrow 1,\ u_\F(t,y) \rightarrow 0$ as $|y| \rightarrow \infty$.  We also introduce here the notation $H(\rho_\F)$ for the pressure potential:
\begin{equation}\label{P-potential}
H(\rho_\F)=\rho_\F\int\limits_{1}^{\rho_\F} \frac{p(z)}{z^2}\ dz.
\end{equation}
In terms of the new state variable, the interface condition \eqref{b.c-1} is 
\begin{align}\label{chg of variable:Navier}
u_\F \cdot n = u_{\mc S}\cdot n , \ \ \ (\nu \sigma(u_\F) n )\times n = -\alpha(u_\F-u_{\mc S}) \times n , \  \alpha \geq 0,  \ \  \text{ on } Q_{\partial \mc S_0}, 
\end{align}
Now, we give the 
meaning of solution to the  
system 
\eqref{chg of var mass:fluid}--\eqref{chg of variable:Navier}. In the rest of the paper, sometimes we denote: 
\begin{align}\label{Notion-rho-u}
\rho: = (1-\mathds{1}_{\mc S_0}) \rho_{\F} + \mathds{1}_{\mc S_0} \rho_{\S} \   \text{ and } \
u= (1-\mathds{1}_{\mc S_0}) u_{\F} + \mathds{1}_{\mc S_0} u_{\S} \ \text{ in } \,  (0,T)\times \R^3. 
\end{align}
Let us introduce the following space
\begin{equation*}
\mc{H}=\left\{ \phi \in L^2(\mathbb{R}^3) \mid  \mathbb{D}(\phi)=0 \mbox{ in } {\mc{S}_{0}} \right\} .
\end{equation*}
where $\mathbb{D}(\phi)= \frac{1}{2}(\nabla \phi + \nabla^\top \phi)$. 
According to \cite[Lemma 1.1, p.18]{Temam-plasticity},  for any $\phi \in \mc{H}$, there exist $\ell_{\phi} \in \mathbb{R}^3$ and $\omega_{\phi} \in \mathbb{R}^3$ such that 
$\phi(y)= \ell_{\phi}
+ \omega_{\phi} \times y  \mbox{ for all }y \in \mc{S}_{0}$.  
We hereby denote $\phi_{\mc S}(y) : = \ell_\phi + \omega_\phi \times y$  for all $y \in \mc{S}_{0}.$ We consider the space $L^2(\mathbb{R}^3)$ with the following inner product: 
\begin{equation*} 
\left(\phi, \psi\right)_{\mc{H}} = \int\limits_{\mc{F}_{0}} \rho_\F\phi \cdot \psi\,dy+ \int\limits_{\mc{S}_0} \rho_{\mc{S}} \phi \cdot \psi \, dy. 
\end{equation*}
In fact, for $\phi, \psi \in \mc{H}$, we have 
\begin{equation}\label{inner product:W} 
\left(\phi, \psi\right)_{\mc{H}} = \int\limits_{\mc{F}_{0}} \rho_\F \phi \cdot \psi\,dy + m\ell_{\phi}\cdot \ell_{\psi} + J_{0} \omega_{\phi}\cdot \omega_{\psi}. 
\end{equation}
 The norm associated with the above inner product is denoted by $\|\cdot\|_{\mc{H}}=\left(\cdot, \cdot\right)^{1/2}_{\mc{H}}$. We  further define the space 
\begin{equation*} 
 {\mc{V}}=\left\{ \phi \in {\mc H} \mid \int\limits_{\F_0} |\nabla \phi(y)|^2   dy < \infty \right\}, 
 \end{equation*}
 with its norm defined as
 \begin{equation}\label{norm-V}
 \|\phi\|_{\mc{V}} = \|\phi\|_{\mc H} + \|\nabla \phi\|_{L^2(\F_0)}.  
 \end{equation}
 We also introduce the space 
 \begin{equation*} 
 \widetilde{{\mc{V}}}=\left\{ \phi \in {\mc H} \mid \int\limits_{\mc F_0} |\nabla \phi(y)|^2 (1+|y|^2)\, dy < \infty \right\} 
 \end{equation*}
 with its norm defined as
 \begin{equation}\label{norm-V-tilde}
 \|\phi\|_{\widetilde{\mc{V}}} = \|\phi\|_{\mc H} + \|\nabla \phi\|_{L^2(\mc F_0, (1+|y|^2)^{\frac{1}{2}} dy)}. 
 \end{equation}
 
Let us  write  the following definition.  
\begin{defin}\label{23:54} Let $T> 0$ and  
assume that the initial data $(\rho_0,q_0)$ satisfy 
  \begin{align}\label{init}
  {\rho_{0}-1} \in L^{\gamma}(\mathbb{R}^3),\quad &\rho_{0} \geq 0 \mbox{ a.e. in }\mathbb{R}^3, \text{ with } \rho_0=\rho_{0,\F} \text{ in } \F_0, \ \rho_0=\rho_{0,\S} \text{ in } \mc S_0 , \\
  (H(\rho_{0,\F})-&\frac{\partial H}{\partial\rho}(1)(\rho_{0,\F}-1)-H(1))\in L^1(\F_0),  \label{init0} \\
  \label{init1}
  q_{{0}} \in L^{\frac{2\gamma}{\gamma+1}}(\mathbb{R}^3), \quad &q_{{0}}\mathds{1}_{\{\rho_{0}=0\}}=0 \mbox{ a.e. in }\mathbb{R}^3,\quad \dfrac{|q_{{0}}|^2}{\rho_{0}}\mathds{1}_{\{\rho_{0}>0\}}\in L^1(\mathbb{R}^3), \text{ with }\\
  \label{init2}
 q_0=q_{0,\F} \text{ in } \F_0 , \ \ &\frac{q_0}{\rho_0}= \ell_0+ \omega_0 \times y \mbox{ on } \mc{S}_0 \mbox{ and }\ell_0,\, \omega_0 \in \R^3.
  \end{align}
Then, a pair $(\rho,u)$ is a weak solution to system \eqref{chg of var mass:fluid}--\eqref{chg of variable:Navier} if the following conditions hold true:
\begin{itemize} \item $\rho \geq 0$,  
${\rho-1 \in L^{\infty}(0,T; L^\gamma(\mathbb R^3))}$.

\item $u \in L^\infty(0,T; \mc H) \cap L^2(0,T; \mc V)$. 


\item The equation of continuity \eqref{chg of var mass:fluid} is satisfied in the weak sense, i.e., 
\begin{equation}\label{weakform-continuity} \int\limits_{0}^{t}\int\limits_{\mathbb R^3} \left[\rho \frac{\partial \psi}{\partial s} + \rho (u-u_{\mc{S}})\cdot  \nabla \psi\right]\,dy\,ds = \int\limits_{\mathbb R^3} \rho(t,y)\psi(t,y) \, dy  - 
\int\limits_{\mathbb R^3}  \rho_0\psi(0,y) \, dy ,  
\end{equation} 
for any test function $\psi \in C_c^{\infty}([0,T]\times \mathbb R^3)$.

Also, a renormalized continuity equation holds in a weak sense, i.e., \begin{equation*}  \int\limits_{0}^{t}\int\limits_{\mathbb{R}^3} b(\rho)\left[\frac{\partial \psi}{\partial s} + (u-u_{\mc{S}}) \cdot  \nabla \psi\right]\,dy\,ds 
= \int\limits_{\mathbb R^3}b(\rho(t,y))\phi(t,y) \, dy  - \int\limits_{\mathbb{R}^3} b(\rho_0)\psi(0,y) \, dy ,
\end{equation*} 
for any test function $\psi \in C_c^{\infty}([0,T]\times \mathbb{R}^3)$ and for all $b \in C^1(\mathbb{R})$. 

\item  Balance of linear momentum holds in a weak sense, i.e., for all 
$\phi \in C^\infty([0,T]; {\mc{H}})$ such that $\phi |_{\overline{\mc F_0}}\in C^\infty([0,T]; C_c^\infty(\overline{\mc F_0}))$ with $\phi\cdot n=\phi_{\S}\cdot n$ on $\partial \S_0$,  the following relation holds:
\begin{align}\label{weakform-momentum}
&\int\limits_{\mc{F}_{0}} \rho_\F u_\F(t,y)\cdot \phi(t,y)\,dy + m\ell(t)\cdot \ell_{\phi}(t)
 + J_{0}\omega(t)\cdot \omega_{\phi}(t)  
  - \int\limits_{\mc{F}_{0}} q_{0,\F} \cdot \phi(0,y)\,dy - m\ell_0\cdot \ell_{\phi}(0) - J_{0}\omega_0\cdot \omega_{\phi}(0)  \nonumber\\
&=  \int\limits_{0}^{t} \int\limits_{\mc{F}_{0}}\rho_\F u_\F \cdot \frac{\partial \phi}{\partial s}\,dy\,ds + \int\limits_{0}^{t}m\ell\cdot \ell'_{\phi}\,ds
+ \int\limits_{0}^{t}
J_{0}\omega\cdot \omega'_{\phi}\,ds +\int\limits_{0}^{t}\int\limits_{\mc{F}_{0}} \left[ \rho_\F(u_\F-u_{\mc{S}})\otimes u_\F \right] : \mathbb D
(\phi)\,dy\,ds  \nonumber \\
&  - \int\limits_{0}^{t}\int\limits_{\mc{F}_{0}} \operatorname{det} (\rho_\F \omega, u_\F, \phi)\,dy\,ds + \int\limits_{0}^{t}
\operatorname{det}(m \ell ,\omega,\ell_{\phi})\,ds 
 + \int\limits_{0}^{t} \operatorname{det}(J_{0}\omega,\omega,\omega_{\phi}) \,ds
\notag \\
& -  \int\limits_{0}^{t}\int\limits_{\mc{F}_{0}} \left(\nu \sigma(u_\F) - \frac{1}{\varepsilon^2}p(\rho_\F)\mathbb{I}\right): \mathbb D (\phi)\,dy\,ds - \alpha \int\limits_0^t \int\limits_{\partial \mc S_0} (u_\F-u_{\mc S})\cdot (\phi-\phi_{\mc S}) \, d \Gamma \, ds.
 \end{align}

\item Moreover, the following energy inequality holds: 
\begin{align}\label{energy}
&\frac12\bigg(\int\limits_{\F_0}  \rho_\F|u_\F|^2(t, \cdot) \, dy + m|\ell(t)|^2 + J_0|\omega(t)|^2\bigg)  + \frac{1}{\varepsilon^2} \int\limits_{\mc{F}_0}  {\left(H(\rho_{\F})-\frac{\partial H}{\partial\rho}(1)(\rho_{\F}-1)-H(1)\right)(t,\cdot) d y} \notag \\
&+\nu \int\limits_0^t\int\limits_{\mc{F}_0} \sigma(u_\F): \mathbb D(u_\F) \, dy \, ds    + \alpha \int\limits_0^t \int\limits_{\partial \mc S_0} |u_\F-u_{\mc S}|^2 \, d\Gamma \, d s \leq  
  \int\limits_{\F_0} \frac{1}{2}\bigg(\dfrac{|q_{0,\F}|^2}{\rho_{0,\F}}\mathds{1}_{\{\rho_{0,\F}>0\}} \, dy + m|\ell_0|^2+J_0|\omega_0|^2 \bigg)\\ &+\frac{1}{\varepsilon^2} \int\limits_{\mc{F}_0} {\left(H(\rho_{0,\F})-\frac{\partial H}{\partial\rho}(1)(\rho_{0,\F}-1)-H(1)\right)} \, dy \notag
\end{align}
for a.a. $t\in (0,T)$.
\end{itemize}
\end{defin}

\begin{remark}\label{Remark-detailed-norms}
Observe that, we can use the definition of the inner product  of the space $\mc{H}$ to write
\begin{align*}
&\int\limits_{\mc{F}_{0}} \rho_\F u_\F(t,y)\cdot \phi(t,y)\,dy + m\ell(t)\cdot \ell_{\phi}(t)
 + J_{0}\omega(t)\cdot \omega_{\phi}(t)
 - \int\limits_{\mc{F}_{0}} q_{0,\F}\cdot \phi(0,y)\,dy - m\ell_0\cdot \ell_{\phi}(0) - J_{0}\omega_0\cdot \omega_{\phi}(0) \\
& = \left(u,\phi\right)_{\mc{H}}(t) - \left(\frac{q_0}{\rho_0},\phi(\cdot,0)\right)_{\mc{H}}
\end{align*}
in the momentum balance \eqref{weakform-momentum}.
Similarly, 
\begin{equation*}
\int\limits_{\mc{F}_{0}}\rho_\F u_\F \cdot \frac{\partial \phi}{\partial s}\,dy\,ds + m\ell\cdot \ell'_{\phi}\,ds
+ J_{0}\omega\cdot \omega'_{\phi}\,ds = \left(u,\frac{\partial \phi}{\partial s}\right)_{\mc{H}}.
\end{equation*}
If there is no confusion, for simplicity, we shall often abuse the notations:  
\begin{align}\label{convention}
\int\limits_{\mathbb R^3} \rho \phi \cdot \psi \, dy   =  (\phi, \psi)_{\mc H} =  \int\limits_{\F_0} \rho_\F \phi\cdot  \psi \, dy  + m\ell_\phi\cdot \ell_\psi + J_0 \omega_\phi \cdot \omega_\psi .
\end{align}
\end{remark}

 We can establish the following existence result for the weak solution to system \eqref{chg of var mass:fluid}--\eqref{chg of variable:Navier}, see for instance \cite{Rmas-Roy-Necasova} and \cite{KNN}.
 \begin{theorem}\label{NS-body}
  Let $\mc{S}_0 \subset \mathbb{R}^3$ be a $C^{1,1}$ bounded,  closed, simply connected set and $\mc{F}_0= \mathbb{R}^3\setminus \mc{S}_0$. Suppose the pressure is given by \eqref{P-form-new}. Assume that the initial data satisfy \eqref{init}--\eqref{init2}. 
 Then, for any $T>0$ there exists a weak solution $(\rho,u)$ to system \eqref{chg of var mass:fluid}--\eqref{chg of variable:Navier} in the sense of Definition \ref{23:54}.
  \end{theorem}
  




\subsection{Case of the Euler equation}    Let us consider ``incompressible Euler equation + rigid body" system  \eqref{momentum:fluidE}--\eqref{initialcondE}. We consider the following change of variables to rewrite the system in a fixed domain:
\begin{equation*} u^{E}_\F(t,y) =(\Q(t)^{E})^{\top}U^{E}_\F(t, \Q^{E}(t)y+h^{E}(t)), \quad  p^{E}(t,y)= P^{E}(t, \Q^{E}(t)y+h^{E}(t)),
\end{equation*}
\begin{equation*}
\ell^{E}(t) = (\Q^{E}(t))^{\top}(h^{E})'(t),\quad \omega^{E}(t)=(\Q^{E}(t))^{\top}{\Omega^{E}}(t).
\end{equation*}
Under this change of variables, equations \eqref{momentum:fluidE}--\eqref{initialcondE} have been transformed in the fixed domain as 
\begin{align}  
\frac{\partial }{\partial t}u^{E}_\F + (u^E_\F - u^E_{\mc{S}}) \cdot \nabla u^E_\F + \omega^{E} \times u^{E}_\F + \nabla p^{E} &= 0 \ \ \qquad \mbox{ in } (0,T)\times \mc{F}_0 , \label{chg of var momentum:fluidE} \\
\operatorname{div}\,u^{E}_\F &=0 \ \ \qquad \mbox{ in } (0,T)\times \mc{F}_0 , \label{chg of var mass:fluidE} \\
 u^{E}_\F\cdot n &= u^{E}_{\mc{S}}\cdot n  \  \ \mbox{ on }  \ (0,T)\times \partial \mc{S}_{0} ,  \label{chg of var boundaryE} \end{align} 
\begin{align} 
m(\ell^{E})'&= \int\limits_{\partial \mc{S}_{0}} p^{E} n\, d\Gamma + m\ell^{E} \times \omega^{E}, \label{chg of var linear momentum:bodyE}\\ 
J_{0}(\omega^{E})' &= \int\limits_{\partial \mc{S}_{0}} y \times p^{E} n\, d\Gamma  + J_{0}\omega^{E} \times \omega^{E}, \label{chg of var angular momentum:bodyE} \end{align} 
\begin{equation}\label{chg of var initial condE}  
\begin{aligned}
& u^{E}_\F(0,y)=u_{0,\F}^{E} ,\  h^{E}(0)=0,\ \ell^{E}(0)=\ell^{E}_{0},\ \omega^{E}(0)=\omega^{E}_{0}, \\
& \text{with } \  
 u^{E}_{\mc{S}}(t,y)= \ell^{E}(t) + \omega^{E}(t)\times y \ \text{ for } \ y \in \mc S_0, \\
& \qquad \ \ u^E_{\mc S}(0,y)= u^E_{0,\mc S} = \ell^E_0 + \omega^E_0 \times y \ \text{ for } \ y \in \mc S_0 .  
\end{aligned}
\end{equation}


 Let us  define the space 
\begin{align}\label{space-H}
\mc{H}^E := \left\{ \phi \in L^2(\mathbb R^3) \mid \operatorname{div} \phi = 0 \text{ in } \mathbb R^3, \ \ \mathbb D(\phi)=0 \text{ in } \mc S_0  \right\} ,
\end{align} 
Furthermore, for $\phi, \psi \in \mc{H}^E$, the inner product is defined by 
\begin{equation}\label{inner product:Euler} 
{\left(\phi, \psi\right)_{\mc{H}^E} = \int\limits_{\mc{F}_{0}}  \phi \cdot \psi\,dy + m\ell_{\phi}\cdot \ell_{\psi} + J_{0} \omega_{\phi}\cdot \omega_{\psi}. } 
\end{equation}
 The norm associated with the above inner product is denoted by $\|\cdot\|_{\mc{H}^E}=\left(\cdot, \cdot\right)^{1/2}_{\mc{H}^E}$.

We can follow \cite[Theorem 2.4]{Wang-Zang} and \cite[Theorem 5]{MR2993933} to obtain 
the following existence--uniqueness result of the solution to the ``incompressible Euler + rigid body" system.  For our convenience, we denote 
\begin{align}
&u^E : = (1-\mathds{1}_{\mc S_0})u^E_\F  + \mathds{1}_{\mc S_0} u^E_{\mc S} \ \text{ in } \ (0,T)\times \R^3 , \text{ and} \\
& u^E_0 : = (1-\mathds{1}_{\mc S_0})u^E_{0,\F}  + \mathds{1}_{\mc S_0} u^E_{0,\mc S} \ \text{ in } \ \R^3 . 
\end{align}
\begin{theorem}\label{Thm-Euler-body}
Let $s>5/2$, $u^E_{0,\F}\in H^s(\mc F_0)$, $\mathrm{div}\,  u^E_{0,\F} =0$, $\mathrm{curl}\,u^E_{0,\F}|_{\mc F_0}$ is compactly supported  and $u^E_{0,\F}\cdot n = (\ell^E_0 + \omega^E_0\times y)\cdot n$ on $\partial {\mc S}_0$. Then, there exists some $T>0$ and a unique solution $(u^E_\F, p^E, \ell^E, \omega^E)$ to \eqref{chg of var momentum:fluidE}--\eqref{chg of var initial condE}   such that
\begin{equation}
\label{regularity-Euler}
\begin{aligned}
u^E_\F \in C([0,T]; H^s(\mc F_0)), \ \ &\nabla p^E \in C([0,T]; H^{s-1}(\mc F_0)) ,\ \nabla u^E_\F \in C([0,T];L^2(\mc F_0, (1+|y|^2)^{\frac12} dy)), \\
& \qquad \qquad \qquad  \ell^E , \, \omega^E \in C^1([0,T]; \mathbb R^3) . 
\end{aligned}
\end{equation}
\end{theorem}



\subsection{Main result}

We can now state the  main result of the paper.

\begin{theorem}\label{main-thm}
Let $\mc{S}_0 \subset \mathbb{R}^3$ be a smooth, bounded, closed, simply connected set and $\mc{F}_0= \mathbb{R}^3\setminus \mc{S}_0$.
Let  $(u^{E}_\F,p^{E},\ell^{E},\omega^{E})$ be the strong solution to system \eqref{chg of var momentum:fluidE}--\eqref{chg of var initial condE} corresponding to an
initial data $(u^{E}_{0,\F},\ell_0^{E},\omega_0^{E})$ as in \cref{Thm-Euler-body}. Let $(\rho_0,q_0)$ be an initial data satisfying 
\eqref{init}--\eqref{init2}, the pressure $p(\rho_\F)$ and pressure potential $H(\rho_\F)$ are given by \eqref{P-form-new} and \eqref{P-potential} respectively and $(\rho,u)$ be an associated weak solution to system \eqref{chg of var mass:fluid}--\eqref{chg of variable:Navier}  as given by \cref{NS-body}.
Assume that $\alpha=\alpha_{\varepsilon,\nu}\geq0$ and $\alpha_{\varepsilon,\nu}\to0$ as $(\varepsilon,\nu)\to(0,0)$.  We further suppose that
\begin{equation}\label{Thm-Assum-1}
\frac{1}{2}\int\limits_{\mathbb{R}^3}\rho_0\left|\frac{q_0}{\rho_0}-u_0^{E}\right|^2 dy + \frac{1}{\varepsilon^2}\int\limits_{\mc{F}_0}\left(H(\rho_{0,\F})-\frac{\partial H}{\partial\rho}(1)(\rho_{0,\F}-1)-H(1)\right) dy \rightarrow 0 \ \mbox{ as }\varepsilon\rightarrow 0,\ \nu\rightarrow 0, 
\end{equation}
Then
\begin{equation}\label{main-result-thm-1}
\frac{1}{2}\int\limits_{\mathbb{R}^3}\rho\left|u-u^{E}\right|^2  dy + \frac{1}{\varepsilon^2}\int\limits_{\mc{F}_0}\left(H(\rho_\F)-\frac{\partial H}{\partial\rho}(1)(\rho_\F-1)-H(1)\right) dy \rightarrow 0 \  \mbox{ as }\varepsilon\rightarrow 0,\ \nu\rightarrow 0.
\end{equation}
\end{theorem}

\section{Proof of the main result}\label{Sec-Main-Proof}


Let us  prove Theorem \ref{main-thm}. We shall establish this result by proving  a relative energy inequality based on the works by Feireisl and coauthors: \cite{FeJiNo,FeNoSun} for the bounded domains  and \cite{Eduard-Sarka-Sun} for the expanding domains. Here, it is worth mentioning that the relative energy inequality has been established by  Kreml, Ne\v{c}asov\'{a}, Piasecki \cite{KrNePi20} for the case of motion of a  rigid body in the compressible fluids,  and  by  Eiter, Ne\v{c}asov\'{a}, Oschmann \cite{ENO}  for the motion of a rotating body in the compressible fluids. The case with inflow-outflow the weak-strong uniqueness was derived, see \cite{NR}\footnote{The incompressible variant of weak-strong uniqueness can be found in the work of Chemetov et al. \cite{CNM}}


\subsection{Relative Energy Inequality}\label{Sec-Relative-Noslip}

For a weak solution $(\rho,u)$ to the system \eqref{chg of var mass:fluid}--\eqref{chg of variable:Navier} and a pair of test functions $(r, U)$, we introduce the following notation for the relative energy:
\begin{align}\label{Expression-Relative-energy}
 \mc{E}([\rho,u]\mid [r,U])(\tau):&= \frac{1}{2}\int\limits_{\mathbb{R}^3}\rho\left|u-U\right|^2(\tau)\, dy + \frac{1}{\varepsilon^2}\int\limits_{\mc{F}_0}\left(H(\rho)-\frac{\partial H}{\partial\rho}(r)(\rho-r)-H(r)\right)(\tau)\, dy \notag \\
 & =\frac{1}{2}\int\limits_{\mc F_0} \rho_{\mc F} |u_{\mc F}-U|^2 (\tau)\, dy + m |\ell-\ell_{U}|^2 + J_0|\omega-\omega_U|^2 \notag \\
 & \quad + \frac{1}{\veps^2}  \int\limits_{\mc F_0} \left( H(\rho_{\mc F} ) -  \frac{\partial H}{\partial \rho}(\rho_{\mc F} -r) - H(r) \right)(\tau) \, dy 
 \end{align}
 for a.a $\tau\in (0,T)$, where $H(\cdot)$ is defined in \eqref{P-potential}.

\begin{theorem}\label{rel-energy}
Let $\mc{S}_0 \subset \mathbb{R}^3$ be a $C^{1,1}$ bounded,  closed, simply connected set and $\mc{F}_0= \mathbb{R}^3\setminus \mc{S}_0$. Suppose the pressure is given by \eqref{P-form-new}. Let $(\rho_0,q_0)$ be initial data satisfying \eqref{init}--\eqref{init2} and $(\rho,u)$ be an associated weak solution to system \eqref{chg of var mass:fluid}--\eqref{chg of variable:Navier} as given by \cref{NS-body}. Then $(\rho,u)$ satisfies the following relative energy inequality:
 \begin{align}\label{Rel-energy}
 \mc{E}\left([\rho,u]\mid [r,U]\right)(t) + \nu \int\limits_0^{t}\int\limits_{\mc{F}_0} \sigma(u_\F) :\mathbb D (u_\F) \, dy \, ds + \alpha \int\limits_0^t \int\limits_{\partial \mc S_0} |u_\F-u_{\mc S}|^2 \, d \Gamma \, ds \notag \\
  \leq \mc{E}\left([\rho_0,q_0/\rho_0]\mid [r(0),U(0)]\right) + \int\limits_0^{t} \mc{R}(\rho,u,U)(s)\, ds,
 \end{align}
 for a.a. $t\in(0,T)$ and for any
\begin{equation}\label{rel:test}
\begin{aligned}
U \in C^\infty([0,T]; {\mc{H}}) &\text{ such that } \, U|_{\overline{\mc F_0}}\in C^\infty([0,T]; C_c^\infty(\overline{\mc F_0})) \text{ with } U\cdot n=U_{\mc S}\cdot n \text{ on } \partial \S_0
\\
&\text{ and } \, r\in C^\infty([0,T] \times  \mathbb R^3) . 
\end{aligned}
 \end{equation}
 The remainder term $\mc{R}$ is given by
\begin{align}\label{Remainder-term}
& \mathcal R(\rho, u, U)(t) \notag \\ 
& = 
\nu  \int\limits_{\mc{F}_0}   \sigma(u_{\F}) :  \mathbb D(U) \, dy  +  \int\limits_{\mc F_0}\left[ \rho \frac{\partial U}{\partial s}\cdot(U-u_\F) + \rho_\F(u_{\F}-u_{\mc{S}}) \cdot \mathbb D(U)  \cdot (U-u_{\F}) \right]  
dy  \notag \\
& +  m (\ell_{U} -\ell)\cdot \ell'_U  + J_0 (\omega_U -\omega)\cdot \omega'_U
+ \int\limits_{\mc{F}_{0}} \operatorname{det} (\rho_\F \omega, u_\F, U)\,dy - 
\operatorname{det}(m \ell, \omega,\ell_{U}) 
 -  \operatorname{det}(J_{0}\omega,\omega,\omega_{U}) \notag \\ 
&  - \frac{1}{\veps^2}\int\limits_{\mc{F}_0}  p(\rho_\F) \operatorname{div} U \, dy
 + \frac{1}{\veps^2}\int\limits_{\mathbb R^3} (r-\rho) \frac{\partial H^\prime(r)}{\partial s} \,  dy
 - \frac{1}{\veps^2}\int\limits_{\mathbb R^3} \rho(u-u_{\mc{S}}) \cdot \nabla H'(r) \,  dy 
 \notag \\
 &+ \alpha \int\limits_0^t \int\limits_{\partial \mc S_0} (u_{\F}-u_{\mc S})\cdot (U-U_{\mc S}) \, d\Gamma \, ds 
  + \frac{1}{\veps^2} \int\limits_{\mc S_0} \bigg( \frac{\partial H}{\partial \rho}(r)(\rho_{\mc S}-r) + H(r)\bigg) (t,\cdot) \, dy \notag \\
  &- \frac{1}{\veps^2}\int\limits_{\mc S_0} \frac{\partial H}{\partial \rho}(r(0,\cdot)) (\rho_{\mc S} - r(0,\cdot)) -H(r)(0,\cdot) \bigg) \, dy ,
\end{align} 
 where $U(t,y)= \ell_{U}(t)
+ \omega_{U}(t) \times y   \ \mbox{ for all }y \in \mc{S}_{0}.$ 
 \end{theorem}
\begin{proof} 
 We begin with testing the momentum equation \eqref{weakform-momentum} by $U$, resulting the following relation:
\begin{align}\label{weakform-momentum-U}
& \int\limits_{\mc{F}_{0}} \rho_\F u_\F(t,y)\cdot U(t,y)\,dy + m\ell(t)\cdot \ell_{U}(t)
 + J_{0}\omega(t)\cdot \omega_{U}(t) \notag \\ & - \int\limits_{\mc{F}_{0}} q_{0,\F} \cdot U(0,y)\,dy - m\ell_0\cdot \ell_{U}(0) - J_{0} \omega_0 \cdot \omega_{U}(0) \notag \\ 
 & =  \int\limits_{0}^{t} \int\limits_{\mc{F}_{0}}\rho_\F u_\F \cdot \frac{\partial U}{\partial s}\,dy\,ds + \int\limits_{0}^{t}m\ell\cdot \ell'_{U}\,ds
+ \int\limits_{0}^{t} J_{0}\omega\cdot \omega'_{U}\,ds +\int\limits_{0}^{t}\int\limits_{\mc{F}_{0}} \left[\rho_\F(u_\F-u_{\mc{S}}) \otimes u_\F \right] : \mathbb D (U)  \,dy\,ds \notag \\
& - \int\limits_{0}^{t}\int\limits_{\mc{F}_{0}} \operatorname{det} (\rho_\F \omega, u_\F, U)\,dy\,ds  + \int\limits_{0}^{t}
\operatorname{det}(m \ell,\omega,\ell_{U})\,ds 
 + \int\limits_{0}^{t} \operatorname{det}(J_{0}\omega,\omega,\omega_{U}) \,ds   \notag \\ & -  \int\limits_{0}^{t}\int\limits_{\mc{F}_{0}} \left(\nu \sigma(u_\F) - \frac{1}{\varepsilon^2}p(\rho_\F)\mathbb{I}\right): \mathbb D (U) \,dy\,ds - 
 \alpha \int\limits_0^t \int\limits_{\partial \mc S_0} (u_\F-u_{\mc S})\cdot (U-U_{\mc S}) \, d\Gamma \, ds .
 \end{align}
Next, we would like to test the continuity equation
\eqref{weakform-continuity} with $\frac{1}{2}|U|^2$.
However, since the tangential components of $U$ may be discontinuous
across $\partial\mc S_0$, the function $\frac{1}{2}|U|^2$
is not necessarily an admissible test function.

To overcome this difficulty, let
$\psi\in C_c^\infty([0,T]\times\mathbb R^3)$ be a smooth extension
of $\frac{1}{2}|U|^2|_{\mc F_0}$.
Taking $\psi$ as a test function in \eqref{weakform-continuity}
and observing that $\rho_{\mc S}$ is independent of time
in the body frame and $u=u_{\mc S}$ in $\mc S_0$, we have
\begin{align*}
\int\limits_0^t\int\limits_{\mc S_0}
\rho_{\mc S}\frac{\partial\psi}{\partial s}\,dy\,ds
=
\int\limits_{\mc S_0}\rho_{\mc S}\psi(t,y)\,dy
-
\int\limits_{\mc S_0}\rho_{\mc S}\psi(0,y)\,dy.
\end{align*}
Consequently, the contributions from the solid domain cancel
in \eqref{weakform-continuity}, yielding
\begin{align*}
&\int\limits_0^t\int\limits_{\mc F_0}
\left[
\rho_\F U\cdot\frac{\partial U}{\partial s}
+
\rho_\F\big((u_\F-u_{\mc S})\cdot\nabla U\big)\cdot U
\right]\,dy\,ds\\
&\qquad =
\frac{1}{2}\int\limits_{\mc F_0}
\rho_\F(t,y)|U(t,y)|^2\,dy
-
\frac{1}{2}\int\limits_{\mc F_0}
\rho_{0,\F}|U(0,y)|^2\,dy.
\end{align*}
On the other hand, using again the time independence of
$\rho_{\mc S}$, we obtain
\begin{align*}
\int\limits_0^t\int\limits_{\mc S_0}
\rho_{\mc S}U_{\mc S}\cdot
\frac{\partial U_{\mc S}}{\partial s}\,dy\,ds
&=
\frac{1}{2}\int\limits_{\mc S_0}
\rho_{\mc S}|U_{\mc S}(t,y)|^2\,dy -
\frac{1}{2}\int\limits_{\mc S_0}
\rho_{\mc S}|U_{\mc S}(0,y)|^2\,dy.
\end{align*}
Adding the above two identities, we deduce
\begin{equation}\label{weakform-continuity-U}
\begin{aligned}
&\int\limits_0^t\int\limits_{\mathbb R^3}
\left[
\rho U\cdot\frac{\partial U}{\partial s}
+
\rho\big((u-u_{\mc S})\cdot
\nabla U\big)\cdot U
\right]\,dy\,ds =
\frac{1}{2}\int\limits_{\mathbb R^3}
\rho(t,y)|U(t,y)|^2\,dy
-
\frac{1}{2}\int\limits_{\mathbb R^3}
\rho_0|U(0,y)|^2\,dy.
\end{aligned}
\end{equation} 
Let us define, $H_1(z):= H(z)-H'(1)(z-1)-H(1)$. Summing up the energy inequality \eqref{energy} and \eqref{weakform-continuity-U}, we obtain 
\begin{multline}\label{Energy-interm}
 \frac{1}{2}\int\limits_{\mathbb R^3} \rho\left(|u|^2 + |U|^2  \right)(t,\cdot) \, dy + \frac{1}{\veps^2} \int\limits_{\mc{F}_0} H_1(\rho_\F)(t,\cdot)\, dy+ \nu \int\limits_0^t\int\limits_{\mc{F}_0} \sigma(u_\F): \mathbb D(u_\F) \, dy \, ds \\
 + \alpha \int\limits_0^t\int\limits_{\partial \mc S_0} |u_{\mc F}-u_{\mc S}|^2  d\Gamma\, ds  
 \leq  \int\limits_{0}^{t}\int\limits_{\mathbb{R}^3} \left[\rho U \cdot \frac{\partial U}{\partial s}  + [\rho (u-u_{\mc{S}}) \cdot \nabla U ] \cdot U  \right] dy\,ds \\ 
 + \int\limits_{\mathbb R^3} \left(\frac{|q_0|^2}{2\rho_0} + \frac{|\rho_0 U(0,y)|^2}{2\rho_0}\right)  \mathds{1}_{\{\rho_0>0\}} \, d y  + 
\frac{1}{\veps^2} \int\limits_{\mc{F}_0} H_1(\rho_{0,\F})\, dy 
\end{multline}
for a.a. $t\in (0,T)$. 

Recall that by definition (see \eqref{convention}) and the fact that $u=u_{\mc S}$ in $\mc S_0$, we have 
\begin{align*}
&\int\limits_0^t \int\limits_{\mathbb{R}^3} \left[\rho U \cdot \frac{\partial U}{\partial s}  + [\rho (u-u_{\mc{S}}) \cdot \nabla U ] \cdot U  \right] dy\,ds \\ 
&= \int\limits_{0}^{t}\int\limits_{\mc F_0} \rho_\F U \cdot \frac{\partial U}{\partial s} \, dy \, ds + \int\limits_0^t \left( m \ell_U \cdot \ell'_U + J_0 \omega_U \cdot \omega'_U \right) \, ds + \int\limits_{0}^{t}\int\limits_{\mc F_0} [\rho_\F (u_\F-u_{\mc{S}}) \cdot \nabla U ] \cdot U \, dy \, ds .
\end{align*}
Then, subtracting the relation \eqref{weakform-momentum-U} from \eqref{Energy-interm} we get for a.a.  $t\in (0,T)$: 
\begin{align}\label{Energy-Interm-2}
&\frac{1}{2}\int\limits_{\mathbb R^3} 
\rho\left|u - U\right|^2(t,\cdot) \, dy + \frac{1}{\veps^2} \int\limits_{\mc{F}_0} H_1(\rho_\F)(t,\cdot)\, dy 
+\nu \int\limits_0^t \int\limits_{\mc{F}_0} \sigma(u_\F): \mathbb D(u_\F) \, dy \, ds
+ \alpha \int\limits_0^t \int\limits_{\partial \mc S_0} |u_{\mc F}-u_{\mc S}|^2 d\Gamma\, ds
\notag \\ 
&\leq \int\limits_{\R^3}  \frac{1}{2\rho_0}\left|q_0 - \rho_0 U(0,y)\right|^2 \mathds{1}_{\{\rho_0>0\}}\, dy 
+  \frac{1}{\veps^2} \int\limits_{\mc{F}_0} H_1(\rho_{0,\mc F}) \, dy  
+ \nu \int\limits_0^t \int\limits_{\mc{F}_0} \sigma(u_{\mc F}) :  \mathbb D(U) \, dy \, ds \notag\\
&-\frac{1}{\veps^2} \int\limits_0^t \int\limits_{\mc{F}_0} p(\rho_{\mc F}) \mathbb I : \mathbb D(U) \, dy\, ds 
 +\int\limits_0^t \int\limits_{\mc{F}_0}
 \left[
\rho_{\mc F} \frac{\partial U}{\partial s}\cdot (U-u_{\mc F})
+ \rho(u_{\mc F}-u_{\mc{S}}) \cdot \mathbb D(U) \cdot (U-u_{\mc F}) \right] dy\, ds \notag \\
&+ \int\limits_0^t  m(  \ell_U-\ell)\cdot \ell'_U  \, ds 
 + \int\limits_0^t  J_0 (\omega_U - \omega)\cdot\omega'_U  \, ds  
+ \int\limits_{0}^{t}\int\limits_{\mc{F}_{0}} \operatorname{det} (\rho_{\mc F} \omega, u_{\mc F}, U)\,dy\,ds  \notag \\
& - \int\limits_{0}^{t}
\operatorname{det}(m \ell,\omega,\ell_{U})\,ds
 - \int\limits_{0}^{t} \operatorname{det}(J_{0}\omega,\omega,\omega_{U}) \,ds + \alpha\int\limits_0^t\int\limits_{\partial \mc S_0} (u_{\mc F}-u_{\mc S})\cdot (U-U_{\mc S}) \, d\Gamma \, d s . 
\end{align}
Finally,  we test the continuity equation with $H^\prime(r)$ for  $r\in C^\infty([0,T]\times \R^3)$, that yields
\begin{align}\label{continuity-H-1} \int\limits_{0}^{t}\int\limits_{\mathbb{R}^3} \left[\rho \frac{\partial H^\prime(r)}{\partial s} + \rho (u-u_{\mc{S}})\cdot  \nabla H^\prime(r)\right] dy\,ds = \int\limits_{\mathbb R^3} (\rho H'(r))(t,\cdot) \, dy  - 
\int\limits_{\mathbb{R}^3}  \rho_0 H'(r)(0,\cdot) \, dy   .
\end{align} 
Using the fundamental  theorem of calculus, we further have
\begin{align}\label{continuity-H-2}
    \int\limits_0^t \int\limits_{\mathbb R^3} \frac{\partial p(r)}{\partial s} \, dy\, ds = \int\limits_{\mathbb R^3} p(r)(t,\cdot) \, dy -  \int\limits_{\mathbb R^3} p(r)(0,\cdot) \, dy 
\end{align}
Again, from the relation 
\begin{align*}
H'(r)r - H(r) = p(r) ,
\end{align*}
a direct manipulation gives 
\begin{align}\label{continuity-H-3}
\int\limits_0^t \int\limits_{\mathbb R^3}  r \frac{\partial H'(r)}{\partial s} = \int\limits_0^t \int\limits_{\mathbb R^3} \frac{\partial p(r)}{\partial s} \, dy \, ds.
\end{align}

Combining  \eqref{continuity-H-1}--\eqref{continuity-H-3} with \eqref{Energy-Interm-2}, and writing in a more concrete form, we have  
\begin{align}\label{Energy-Interm-3}
&\frac{1}{2}\int\limits_{\mathbb R^3} 
\rho\left|u - U\right|^2(t,\cdot) \, dy + \frac{1}{\veps^2} \int\limits_{\mc{F}_0}\left( H(\rho_\F) -  \frac{\partial H}{\partial \rho}(r)(\rho_\F - r) - H(r) 
\right) 
(t,\cdot)\, dy \notag \\
& +\nu \int\limits_0^t \int\limits_{\mc{F}_0} \sigma(u_\F) : \mathbb D(u_\F) \, dy \, ds  + \alpha \int\limits_0^t \int\limits_{\partial \mc S_0} |u_{\mc F}-u_{\mc S}|^2 d\Gamma \, ds   
\notag\\
& \leq 
\int\limits_{\R^3}  \frac{1}{2\rho_0}\left|q_0 - \rho_0 U(y,0)\right|^2 \mathds{1}_{\{\rho_0>0\}}\, dy 
+  \frac{1}{\veps^2} \int\limits_{\mc{F}_0} \left(H(\rho_{0,\mc F}) - \frac{\partial H}{\partial \rho}(r(0,\cdot))\left(\rho_{0,\mc F}-r(0,\cdot)\right) - H(r)(0,\cdot) \right) dy \notag \\
& 
+ \nu \int\limits_0^t \int\limits_{\mc{F}_0}   \sigma(u_{\mc F}) :  \mathbb D( U ) \, dy\, ds  + \int\limits_0^t \int\limits_{\mc F_0} \left[  \rho_{\mc F} \frac{\partial U}{\partial s}\cdot (U-u_{\mc F})  + \rho_{\mc F}(u_{\mc F} -u_{\mc{S}}) \cdot \mathbb D(U)  \cdot (U-u_{\mc F}) \right]  
dy \, ds     \notag \\
&  + \int\limits_0^t m (\ell_U - \ell) \cdot  \ell'_{U} \, ds + \int\limits_0^t J_0 (\omega_U - \omega) \cdot \omega'_U \, ds  + \alpha \int\limits_0^t \int\limits_{\partial \mc S_0} (u_{\F}-u_{\mc S})\cdot (U-U_{\mc S})\, d\Gamma \, ds 
 \notag \\ 
&+ \int\limits_{0}^{t}\int\limits_{\mc{F}_{0}} \operatorname{det} (\rho_{\mc F} \omega, u_{\mc F}, U)\,dy\,ds - \int\limits_{0}^{t}
\operatorname{det}(m \ell, \omega,\ell_{U})\,ds
 - \int\limits_{0}^{t} \operatorname{det}(J_{0}\omega,\omega,\omega_{U}) \,ds \notag \\
 &  + 
  \frac{1}{\veps^2}\int\limits_0^t\int\limits_{\mathbb R^3} (r-\rho_{\F}) \frac{\partial H^\prime(r)}{\partial s} \, dy\, ds -  \frac{1}{\veps^2}\int\limits_0^t\int\limits_{\mc{F}_0}  p(\rho_{\mc F}) \operatorname{div} U \,dy\, ds   
 - \frac{1}{\veps^2}\int\limits_0^t\int\limits_{\mathbb R^3} \rho(u-u_{\mc{S}}) \cdot \nabla H'(r) \, dy\, ds  \notag \\
 & 
 + \frac{1}{\veps^2} \int\limits_{\mc S_0} \bigg( \frac{\partial H}{\partial \rho}(r)(\rho_{\mc S}-r) + H(r)\bigg) (t,\cdot) \, dy - \frac{1}{\veps^2}\int\limits_{\mc S_0} \frac{\partial H}{\partial \rho}(r(0,\cdot)) (\rho_{\mc S} - r(0,\cdot)) -H(r)(0,\cdot) \bigg) \, dy 
\end{align}
for a.a.  $t\in (0,T)$. 

This ends the proof of  the relative energy inequality \eqref{Rel-energy}. 
\end{proof}

\begin{cor}[\textbf{Uniform bounds}] \label{Corolary-Noslip}
Suppose that the  assumptions of Theorem \ref{rel-energy} hold true. Then, a weak solutions to system \eqref{chg of var mass:fluid}--\eqref{chg of variable:Navier}
satisfy  the following  bounds: 
\begin{equation}\label{Uniform-bound-compressible}
\begin{aligned}
&\esssup_{t\in [0,T]} \| \sqrt{\rho_\mc F} u_\F (t, \cdot)  \|_{L^2(\F_0; \mathbb R^3)} \leq C , \\
&\esssup_{t\in [0,T]} \left\| \bigg[\frac{\rho_\F-1}{\veps}\bigg]_{\ess} (t, \cdot) \right\|_{L^2(\mc F_0)} \leq C , \\
&\esssup_{t\in [0,T]} \left(  \| [\rho^\gamma_\F]_{\res}(t, \cdot)\|_{L^1(\F_0)} + \|[1]_{\res}(t, \cdot)\|_{L^1(\F_0)}  \right) \leq \veps^2 C  , \\
& \   \sqrt{\nu} \| u_\F \|_{L^2(0,T; W^{1,2}(\mc F_0;\mathbb R^3))} \leq C ,\\
& \ \sqrt{\alpha} \|u_\F - u_{\mc S} \|_{L^2(0,T;L^2(\partial \mc S_0))} \leq C ,
\end{aligned}
\end{equation}
where the constant $C>0$ is independent of $\veps$ or $\nu$. 

In particular, $\|u(t)\|_{\mc H}$ is bounded uniformly in $\nu, \veps$ for almost all $t\in [0,T]$. 
\end{cor}

\begin{proof}
Considering   $U=0$ and $r=1$ in the estimate \eqref{Energy-Interm-3}, we have 
\begin{align}\label{Estimate-frm-Rel-En}
&\frac{1}{2}\int\limits_{\R^3} \rho |u|^2 (\cdot,t)  + \frac{1}{\veps^2} \int\limits_{\mc F_0} \left( H(\rho_\F) - \frac{\partial H}{\partial \rho}(1) (\rho_\F-1) - H(1) \right) (\cdot, t) \, dy  + \nu \int\limits_0^t \int\limits_{\mc F_0} \sigma(u_\F) : \mathbb D(u_\F) \, dy \, ds \notag \\
&+ \alpha \int\limits_0^t \int\limits_{\mc F_0} |u_\F - u_{\mc S}|^2 \, dy\, ds  \leq \int\limits_{\R^3} \frac{|q_0|^2}{2\rho_0}  + \frac{1}{\veps^2} \int\limits_{\mc F_0} \left( H(\rho_{0,\F}) - \frac{\partial H}{\partial \rho}(1) (\rho_{0,\F}-1)  - H(1)  \right) \, dy ,
\end{align}
which is uniform in $\veps$ or $\nu$, thanks to the assumption \eqref{Thm-Assum-1}.

We have the following coercivity properties: for any compact set $K\subset (0,\infty)$, there exists some constant $c(K)$ such that 
\begin{align*}
& H(\rho_\F) - \frac{\partial H}{\partial \rho}(1)(\rho_\F-1) - H(1) \geq c(K) \| \rho_\F - 1 \|_{L^2(\mc F_0)}  \ \text{ if } \, \rho_\F \in K ,\\
& H(\rho_\F) - \frac{\partial H}{\partial \rho}(1)(\rho_\F-1) - H(1) \geq c(K) (1 + \rho^\gamma_\F )  \ \text{ if } \, \rho_\F \in (0,\infty)\setminus K ,
\end{align*}
see for instance \cite[Section 4]{Feireisl-Novotny-INVISCID} (in the context of Navier-Stokes-Fourier system).

Now, 
it is convenient to introduce the following decomposition:  
\begin{align*}
\Sigma = [\Sigma]_{\ess} + [\Sigma]_{\res} , 
\end{align*}
where 
\begin{align*}
[\Sigma]_{\ess} =  \Sigma \mathds{1}_{\{1/2\leq \rho_\F \leq 2\}}, \ \  [\Sigma]_{\res} =  \Sigma - [\Sigma]_{\ess} ,
\end{align*}
 again, we refer  \cite[Section 4]{Feireisl-Novotny-INVISCID}. Consequently, using the estimate \eqref{Estimate-frm-Rel-En} and the assumption \eqref{Thm-Assum-1}, we deduce the bounds in \eqref{Uniform-bound-compressible}.

It remains to establish the fourth bound in
\eqref{Uniform-bound-compressible}.
To this end, we use the following generalized Korn inequality
on the exterior domain $\mc F_0$:
\begin{align*}
\|v\|_{W^{1,2}(\mc F_0)}^2
\leq C \left(
\left\|\mathbb D(v)
-\frac{1}{3}\operatorname{div}v\,\mathbb I
\right\|_{L^2(\mc F_0)}^2
+\|v\|_{L^2(\mc F_0)}^2
\right),
\end{align*}
for every $v\in W^{1,2}(\mc F_0;\mathbb R^3)$. We now estimate the $L^2(\mc F_0)$-norm of $u_\F$.
Using the essential and residual decomposition introduced above,
together with H\"older's inequality and the Sobolev embedding
$W^{1,2}(\mc F_0)\hookrightarrow L^6(\mc F_0)$, we obtain,
for almost every $t\in(0,T)$,
\begin{align*}
\|u_\F\|_{L^2(\mc F_0)}^2
&= \int\limits_{\mc F_0}[|u_\F|^2]_{\ess}\,dy
 + \int\limits_{\mc F_0}[|u_\F|^2]_{\res}\,dy\\
&\leq 2\int\limits_{\mc F_0}\rho_\F|u_\F|^2\,dy
 + \|[1]_{\res}\|_{L^1(\mc F_0)}^{2/3}
   \|u_\F\|_{L^6(\mc F_0)}^2\\
&\leq C+C\veps^{4/3}\|u_\F\|_{W^{1,2}(\mc F_0)}^2,
\end{align*}
where we have used the first and third bounds in
\eqref{Uniform-bound-compressible}.

Consequently, applying the above generalized Korn inequality
to $u_\F$ and taking $\veps$ sufficiently small, we deduce
\begin{align*}
\|u_\F\|_{W^{1,2}(\mc F_0)}^2
\leq C\left(
1+\left\|\mathbb D(u_\F)
-\frac{1}{3}\operatorname{div}u_\F\,\mathbb I
\right\|_{L^2(\mc F_0)}^2
\right).
\end{align*}
Finally, recalling that $\mu>0$ and $\eta\geq 0$, we have
\begin{align*}
\sigma(u_\F):\mathbb D(u_\F)
&=2\mu\left|\mathbb D(u_\F)
-\frac{1}{3}\operatorname{div}u_\F\,\mathbb I\right|^2
+\eta|\operatorname{div}u_\F|^2\\
&\geq 2\mu\left|\mathbb D(u_\F)
-\frac{1}{3}\operatorname{div}u_\F\,\mathbb I\right|^2.
\end{align*}
Therefore, by virtue of \eqref{Estimate-frm-Rel-En},
\begin{align*}
\nu\int\limits_0^T
\|u_\F\|_{W^{1,2}(\mc F_0)}^2\,ds
\leq C\nu T
+C\nu\int\limits_0^T\int\limits_{\mc F_0}
\sigma(u_\F):\mathbb D(u_\F)\,dy\,ds
\leq C,
\end{align*}
which completes the proof.
\end{proof}

 In the sequel, we make use of the Landau notations $o(1)$ and $O(1)$ for quantities respectively converging to $0$ and bounded with respect to the limit $\veps, \,\nu \to 0$. 

\subsection{Proof of Theorem \ref{main-thm}}
This section is devoted to prove the first main result of our paper. 

\begin{proof}
Let us recall the relative energy inequality \eqref{Rel-energy} given by Theorem \ref{rel-energy}.
Regarding suitable test function in the inequality \eqref{Rel-energy}, we can take $U=u^{E}$, $r=1$, and  in particular they satisfy the required property \eqref{rel:test}. 
 With these test functions, from \eqref{Expression-Relative-energy}, we write 
\begin{align}\label{Expres-E-1,U}
\mathcal E([\rho,u]  \mid [1,u^E])(t) = \frac{1}{2}\int\limits_{\mathbb R^3} \rho|u-u^E|^2 (t) \, dy + \frac{1}{\veps^2} \int\limits_{\mc F_0} \Big(  H(\rho_\F) - \frac{\partial H}{\partial \rho}(1)(\rho_\F-1) - H(1) \Big) (t) dy , 
\end{align}
and the relative energy inequality \eqref{Rel-energy} follows to 
\begin{align}\label{Rel-energy-Sec-4.2}
 \mc{E}\left([\rho,u]\mid [1,u^E]\right)(t) + \nu \int\limits_0^{t}\int\limits_{\mc{F}_0} \sigma(u_\F) :\mathbb D (u_\F) \, dy \, ds + \alpha \int\limits_0^t \int\limits_{\partial \mc S_0} |u_\F-u_{\mc S}|^2 \, d \Gamma \, ds \notag \\
  \leq \mc{E}\left([\rho_0,q_0/\rho_0]\mid [1,u^E]\right) + \int\limits_0^{t} \mc{R}(\rho,u,u^E)(s)\, ds,
 \end{align}
 for a.a. $t\in(0,T)$, where
the 
remainder term \eqref{Remainder-term} of the relative energy inequality  has the following expression now: 
\begin{multline}\label{Remainder-term-Sec-4.3}
\mathcal R(\rho, u, u^E)(t) =  
\nu  \int\limits_{\mc{F}_0}   \sigma(u_\F) :  \mathbb D(u^E_\F) \, dy  +  \int\limits_{\mc F_0}\left[ \rho_\F \frac{\partial u^E_\F}{\partial s}\cdot(u^E_\F-u_\F) + \rho_\F(u_\F-u_{\mc{S}}) \cdot \mathbb D(u^E_\F)  \cdot (u^E_\F-u_\F) \right]  
\, dy  \\
 + m (\ell^E-\ell)\cdot (\ell^E)'  +  J_0 (\omega^E -\omega)\cdot (\omega^E)' 
 + \int\limits_{\mc{F}_{0}} \operatorname{det} (\rho_\F \omega, u_\F, u^E_\F)\,dy - 
\operatorname{det}(m \ell, \omega,\ell^E) 
 -  \operatorname{det}(J_{0}\omega,\omega,\omega^E) \\
+ \alpha \int\limits_0^t \int\limits_{\partial \mc S_0} (u_{\F}-u_{\mc S})\cdot (U-U_{\mc S}) \, d\Gamma \, ds
\end{multline}
Our main goal is to show that  
 \begin{align}\label{goal-intermidiate}
|\mc R(\rho, u, u^E)(t)| \lesssim \mc{E}([\rho, u] \mid [1, u^E])(t) + o(1) , 
 \end{align}
 where  $o(1)$ is with respect to $L^1(0,T)$. To prove \eqref{goal-intermidiate}, we begin with the following: 
\begin{align*}
 \bigg| \nu \int\limits_{\mc F_0} \sigma(u_\F) : \mathbb D(u^E_\F) \, dy  \bigg|  
&\leq  \nu^{1/2} \|\nabla u^E_\F\|_{L^2(\mc F_0)} \left(\nu^{1/2}\|\sigma (u_\F)\|_{L^2(\mc F_0)}\right) \leq C\nu^{1/2},
\end{align*} 
where we have used Theorem \ref{Thm-Euler-body} the bound $\eqref{Uniform-bound-compressible}_4$.

\vspace{.2cm}

Next, we compute the boundary integral in \eqref{Remainder-term-Sec-4.3}. 
We have 
 \begin{align*}
\Bigg| \alpha \int\limits_{\partial \mc S_0} (u_\F-u_{\mc S}) \cdot (u^E_\F-u^E_{\mc S}) \, d\Gamma \Bigg| \leq \frac{\alpha}{2} \int\limits_{\partial \mc S_0} |u_\F-u_{\mc S}|^2 \, d \Gamma + \frac{\alpha}{2} \int\limits_{\partial \mc S_0} |u^E_\F-u^E_{\mc S}|^2 \, d \Gamma .
 \end{align*}
The first term in the right-hand side of the above inequality can be absorbed by the associated term in the left-hand side of the relative energy inequality \eqref{Rel-energy-Sec-4.2}, whereas the other term is  $O(\alpha_{\varepsilon,\nu})$ after integration in time and tends to zero as $(\varepsilon,\nu)\to(0,0)$ (see the boundary condition \eqref{chg of variable:Navier}).


\vspace{.2cm}

Let us now  compute  the following:
\begin{align}\label{Term-2-Remainder}
  &\int\limits_{\mc F_0}\left[ \rho_\F \frac{\partial u^E_\F}{\partial s}\cdot(u^E_\F-u_\F) + \rho_\F(u_\F-u_{\mc{S}}) \cdot \mathbb D(u^E_\F)  \cdot (u^E_\F-u_\F) \right]  
 dy  
 + m (\ell^E-\ell)\cdot (\ell^E)' \notag  \\
& \  +  J_0 (\omega^E -\omega)\cdot (\omega^E)' 
 + \int\limits_{\mc{F}_{0}} \operatorname{det} (\rho_\F \omega, u_\F, u^E_\F)\,dy - 
\operatorname{det}(m \ell, \omega,\ell^E) 
 -  \operatorname{det}(J_{0}\omega,\omega,\omega^E) \notag \\
  =& \Bigg[ \int\limits_{\mc F_0} \rho_\F \left[ \frac{\partial u^E_\F}{\partial s} +  (u^E_\F-u^E_{\mc S}) \cdot \nabla u^E_\F \right] \cdot (u^E_\F-u_\F) \, dy + \int\limits_{\mc F_0} \rho_\F \det(\omega^E, u^E_\F, u^E_\F-u_\F) \, dy \Bigg]\notag   \\
& \   + \bigg[m (\ell^E)' \cdot (\ell^E - \ell) 
   + J_0 (\omega^E)' \cdot (\omega^E - \omega)  - m \det (\ell^E, \omega^E, \ell^E-\ell) - \det(J_0 \omega^E, \omega^E, \omega^E -\omega) \bigg]  \notag \\
& \    + \int\limits_{\mc F_0} \rho_\F \left[ (u_\F-u^E_\F) - (u_{\mc S}-u^E_{\mc S})\right] \cdot \nabla u^E_\F \cdot (u^E_\F - u_\F) \, dy   \notag \\
&\ + \Bigg[\int\limits_{\mc{F}_{0}} \rho_\F \operatorname{det}  (\omega, u_\F, u^E_\F)\,dy - 
m \operatorname{det}(\ell, \omega,\ell^E)
 -  \operatorname{det}(J_{0}\omega,\omega,\omega^E)  \Bigg] \notag \\ 
 & \ - \Bigg[\int\limits_{\mc{F}_{0}} \rho_\F \operatorname{det}  (\omega^E, u^E_\F, u^E_\F-u_\F)\,dy -
m \operatorname{det} (\ell^E,\omega^E,\ell^E-\ell) 
 -  \operatorname{det}(J_{0}\omega^E,\omega^E,\omega^E-\omega) \Bigg]  
 \notag  \\
 : =& \sum_{j=1}^5 \mc R_{j}(t) . 
\end{align}
Below, we shall compute all the terms in the right-hand side of \eqref{Term-2-Remainder}.

\vspace{.2cm}
\noindent 
(i) We first observe that (using the equation   \eqref{chg of var momentum:fluidE}  of the target system), 
\begin{multline}\label{Term-R-1}
 \int\limits_0^t \mc R_1(s) \, ds 
 =   \int\limits_0^t\int\limits_{\mc F_0} \rho_\F\left[ \frac{\partial u^E_\F}{\partial s} +   (u^E_\F -u^E_{\mc S}) \cdot \nabla u^E_\F  \right] \cdot (u^E_\F-u_\F) \, dy \, ds 
  +  \int\limits_0^t \int\limits_{\mc F_0} \rho_\F \det(\omega^E, u^E_\F, u^E_\F-u_\F) \, dy \, ds \\
   = -\int\limits_0^t \int\limits_{\mc{F}_0}  \rho_\F(u^E_\F-u_\F)\cdot \nabla p^E \, dy\, ds 
  = 
  \int\limits_0^t \int\limits_{\mc{F}_0} \rho_\F(u_\F-u_{\mc S}) \cdot \nabla p^E \, dy \, ds - 
  \int\limits_0^t \int\limits_{\mc{F}_0} \rho_\F u^E_\F \cdot \nabla p^E \, dy \, ds + \int\limits_0^t \int\limits_{\mc{F}_0}  \rho_\F u_{\mc S} \cdot \nabla p^E \, dy\, ds \\
  =  \int\limits_0^t \int\limits_{\mc{F}_0} 
  \rho_\F(u_\F-u_{\mc S}) \cdot \nabla p^E \, dy\, ds -  \int\limits_0^t \int\limits_{\mc{F}_0} (\rho_\F-1) u^E_\F \cdot \nabla p^E \, dy\, ds - \int\limits_0^t \int\limits_{\mc{F}_0} u^E_\F\cdot \nabla p^E \, dy\, ds \\
    +  \int\limits_0^t \int\limits_{\mc{F}_0} (\rho_\F-1) u_{\mc S} \cdot \nabla p^E \,dy\, ds + \int\limits_0^t \int\limits_{\mc{F}_0}  u_{\mc S} \cdot \nabla p^E \,dy\,ds \\
  =  \int\limits_0^t \int\limits_{\mc{F}_0} 
  \rho_\F(u_\F-u_{\mc S})\cdot \nabla p^E \, dy\, ds 
  + \int\limits_0^t \int\limits_{\mc{F}_0} (\rho_\F-1) u_{\mc S} \cdot \nabla p^E \, dy\, ds  -  \int\limits_0^t \int\limits_{\mc{F}_0} (\rho_\F-1) u^E_\F \cdot \nabla p^E \, dy\, ds \\ 
  \underbrace{- \int\limits_0^t \int\limits_{\partial \mc{S}_0} (p^E n) \cdot u^E_\F \, d\Gamma \, ds 
  + \int\limits_0^t \int\limits_{\partial \mc{S}_0} (p^E n) \cdot u_{\mc S} \, d \Gamma \, ds}_{\mc R_{1,b}}.
\end{multline}

{
Let us focus on the first term in the right-hand side of \eqref{Term-R-1}. By means of the estimates $\eqref{Uniform-bound-compressible}_1$ and $\eqref{Uniform-bound-compressible}_3$, we have 
\begin{align}\label{Limit-rho-u}
\rho_\F u_\F \to \overline{\rho_\F  u_\F} \text{ weakly-}(*) \text{ in } L^\infty(0,T; L^{\frac{2\gamma}{\gamma+1}}(\mc F_0; \mathbb R^3)) \,  \text{ as } \veps, \nu \to 0. 
\end{align}
Moreover, for each compact set $K\subset \mc F_0$, we have 
\begin{align*}
\esssup_{t\in [0,T]}\int\limits_{K} |\rho_\F u_{\mc S}|^{\frac{2\gamma}{\gamma+1}} \, dy < +\infty 
\end{align*}
Thus, for each compact subset $K$ of $\mc F_0$, one has  
\begin{align}\label{Limit-rho-u-s}
\rho_\F u_{\S} \to \overline{\rho_\F  u_\S}  \, \text{ weakly-}(*) \text{ in } L^\infty(0,T; L^{\frac{2\gamma}{\gamma+1}}(K; \mathbb R^3)) \,  \text{ as } \veps, \nu \to 0.
\end{align}
Now, we use the continuity equation \eqref{weakform-continuity}. Considering any test function $\psi\in C_c^\infty([0,T)\times \mc F_0)$  in \eqref{weakform-continuity}, we get
\begin{align}\label{R-1-1-continuity}
\int\limits_0^t \int\limits_{\mc F_0} \rho_\F(u_\F-u_{\S})\cdot \nabla \psi \, dy\, ds  &= \bigg[\int\limits_{\mc F_0} \rho_\F  \psi \, dy\bigg]_0^t - \int\limits_0^t \int\limits_{\mc F_0} \rho_\F \frac{\partial \psi}{\partial s} \, dy\, ds  \notag \\
& =
\bigg[\int\limits_{\mc F_0} (\rho_\F-1)  \psi \, dy\bigg]_0^t - \int\limits_0^t \int\limits_{\mc F_0} (\rho_\F -1) \frac{\partial \psi}{\partial s} \, dy\, ds .
\end{align}
But, we compute
\begin{align*}
&\Bigg| \bigg[\int\limits_{\mc F_0} (\rho_\F-1)  \psi \, dy\bigg]_0^t - \int\limits_0^t \int\limits_{\mc F_0} (\rho_\F -1) \frac{\partial \psi}{\partial s} \, dy\, ds   \Bigg|  \\
& \leq 
C    \left( \veps \left\|  \bigg[\frac{\rho_\F-1}{\veps}\bigg]_{\ess}\right\|_{L^\infty(0,T;L^2(\mc F_0))} +   \| [\rho_\F]_{\res} \|_{L^\infty(0,T;L^\gamma(\mc F_0))}  + \|1_{\res}\|_{L^\infty(0,T;L^1(\mc F_0))}   \right) \\
& \leq C (\veps+\veps^2)    \to 0 \, \text{ as } \, \veps \to 0 ,
\end{align*}
where we have used the estimates \eqref{Uniform-bound-compressible}. 
Using this in \eqref{R-1-1-continuity} and thanks  to the existence of limits \eqref{Limit-rho-u}--\eqref{Limit-rho-u-s}, we have 
\begin{align}\label{Div-free}
\operatorname{div} \left( \overline{\rho_\F u_\F} - \overline{\rho_\F u_{\S} }  \right) = 0 \,  \text{ in } \, \mathcal D^\prime(\mathbb R^3) .
\end{align}
 In particular,   
 \begin{align*}
\int\limits_0^t \int\limits_{\mc F_0} \rho_\F (u_\F - u_{\S}) \cdot \nabla p^E \, dy\, ds \to 0 \, \text{ as } \veps, \nu \to 0 \, \text{ in } L^q(0,T) ,  \ 1\leq q< \infty,
 \end{align*}
 thanks to the fact  \eqref{Div-free} and the interface condition $u_\F\cdot n=u_{\S}\cdot n$ on $\partial \S_0$. 
 
 Let us compute the second  term in the right-hand side of \eqref{Term-R-1}.
To do that, we first consider the following smooth function for $\veps>0$, 
\begin{align}\label{function-chi-R}
\chi_\veps(y) = \begin{dcases}  y,   \ \  \text{if } y\in B_{\veps}:=B\bigg(0,\frac{1}{\veps^\theta}\bigg) \cap \mc F_0, \\
 \frac{y}{{\veps^\theta }|y|}  , \ \ \text{if } y \in \mc F_0 \setminus B_{\veps},  
\end{dcases}
\end{align}
for $\theta>0$ and  choose the function 
\begin{align}\label{u_S-approx}
u_{\mc S, \veps}(t, y) = \ell(t) + \omega(t) \times \chi_\veps(y)  . 
\end{align}
Observe that, 
\begin{align*}
|u_{\S,\veps}|\leq C(1+ 1/\veps^\theta) \text{ in } (0,T)\times \mc F_0 \ \text{ and } \ u_{\mc S, \veps} \to u_{\mc S} \ \text{ as $\veps\to 0$} .  
\end{align*} 
Then, we estimate the term 
\begin{equation*}
    \widetilde {\mc R}^\veps_{1} : = \int\limits_0^t \int\limits_{\mc F_0} (\rho_\F-1) u_{\mc S, \veps} \cdot \nabla p^E \, dy\, ds,
\end{equation*} 
 and pass to the limit w.r.t. $\veps \to 0$.  In fact, we  have
\begin{align*}
&| \widetilde {\mc R}^\veps_{1} | \leq C \left(1+ \frac{1}{\veps^\theta}  \right) \bigg|  \int\limits_0^t\int\limits_{\mc F_0} |\rho_\F-1| |\nabla p^E| \, dy \, ds \bigg|  \\ 
& \leq \frac{C}{\veps^\theta} \int\limits_0^t \Bigg( \veps \left\|\bigg[\frac{\rho_\F-1}{\veps}\bigg]_{\ess}\right\|_{L^2(\mc F_0)} \|\nabla p^E \|_{L^2(\mc F_0)}  + \| [\rho_\F]_{\res} \|_{L^\gamma(\mc F_0)} \|\nabla p^E\|_{L^\frac{\gamma}{\gamma-1}(\mc F_0)} \\ 
& \qquad \qquad \qquad + \|1_{\res}\|_{L^1(\mc F_0)} \|\nabla p^E\|_{L^\infty(\mc F_0)}  \Bigg)\, ds \\
& \leq \frac{C}{\veps^\theta}  \Bigg( \veps \left\| \bigg[\frac{\rho_\F-1}{\veps}\bigg]_{\ess}\right\|_{L^\infty(0,T;L^2(\mc F_0))} \|\nabla p^E \|_{L^1(0,T;L^2(\mc F_0))}  + \| [\rho_\F]_{\res} \|_{L^\infty(0,T;L^\gamma(\mc F_0))} \|\nabla p^E\|_{L^1(0,T;L^\frac{\gamma}{\gamma-1}(\mc F_0))} \\ 
& \qquad \qquad \qquad + \|1_{\res}\|_{L^\infty(0,T;L^1(\mc F_0))} \|\nabla p^E\|_{L^1(0,T;L^\infty(\mc F_0))}  \Bigg) \\
& \leq \frac{C}{\veps^{\theta}} (\veps + \veps^{2/\gamma} +\veps^2 ) ,
\end{align*}
where we have used the estimates \eqref{Uniform-bound-compressible} and the fact that $\nabla p^E \in C([0,T]; H^{s-1}(\mc F_0))$ with $s>\frac{5}{2}$ (see Theorem \ref{Thm-Euler-body}).
 Thus, $|\widetilde{\mc R}^\veps_{1}|\to 0$ as $\veps \to 0$ provided $\theta < \min\{1,  \frac{2}{\gamma}\}$.

 }


The third term in the right-hand side of \eqref{Term-R-1} can also be bounded by $C\veps$. Indeed, we estimate as follows:
\begin{align}\label{term-rho-1-U-p-E}
&\bigg| \int\limits_0^t \int\limits_{\mc F_0} (\rho_\F-1) u^E_\F\cdot \nabla p^E \, dy\, ds \bigg|  \notag \\ 
&\leq \|u^E_\F\|_{L^\infty(0,T)\times \mc F_0)} \Bigg( \veps \left\| \bigg[\frac{\rho_\F-1}{\veps}\bigg]_{\ess}\right\|_{L^\infty(0,T;L^2(\mc F_0))} \|\nabla p^E \|_{L^1(0,T;L^2(\mc F_0))}  \notag \\
& \qquad \qquad 
+ \| [\rho_\F]_{\res} \|_{L^\infty(0,T;L^\gamma(\mc F_0))} \|\nabla p^E\|_{L^1(0,T;L^\frac{\gamma}{\gamma-1}(\mc F_0))} 
 + \|1_{\res}\|_{L^\infty(0,T;L^1(\mc F_0))} \|\nabla p^E\|_{L^1(0,T;L^\infty(\mc F_0))}  \Bigg) \notag \\
& \leq C (\veps + \veps^{2/\gamma} + \veps^2) ,
\end{align}
using   Theorem \ref{Thm-Euler-body} and the estimates \eqref{Uniform-bound-compressible}. 
Therefore, the third term in the right-hand side of 
\eqref{Term-R-1} vanishes as $\veps \to 0$.




\vspace*{.2cm}
\noindent 
(ii) Let us focus on the term $\mc R_2$. Using \eqref{chg of var linear momentum:bodyE}--\eqref{chg of var angular momentum:bodyE}, we have 
\begin{align}\label{Term-R-2}
&\int\limits_0^t \mc R_2(s) \, ds \notag \\
 =& \int\limits_0^t \bigg[m (\ell^E)' \cdot (\ell^E - \ell) 
   + J_0 (\omega^E)' \cdot (\omega^E - \omega)  - m \det (\ell^E, \omega^E, \ell^E-\ell) - \det(J_0 \omega^E, \omega^E, \omega^E -\omega) \bigg] \, ds \notag \\
  =& \int\limits_0^t \int\limits_{\partial \mc S_0} p^E n \cdot (\ell^E-\ell) \, d\Gamma \, ds  + \int\limits_0^t \int\limits_{\partial \mc S_0} (y \times p^E n ) \cdot (\omega^E - \omega) \, d\Gamma \, ds .
\end{align}
Now, observe that if we add  \eqref{Term-R-1} and \eqref{Term-R-2}, the  two terms in the right-hand side of \eqref{Term-R-2} is canceled against the term $\mc R^{1,b}$ of \eqref{Term-R-1} (since $u^E_\F\cdot n=u^E_{\mc S}\cdot n=(\ell^E + \omega^E\times y)\cdot n$ and $u_{\mc S}\cdot n=(\ell + \omega\times y)\cdot n$ on $\partial \mc S_0$).

Therefore, by means of above computations, we have 
\begin{align}\label{Add-T=1=2}
\bigg|\int\limits_0^t \mc R_1(s) \, ds + \int\limits_0^t \mc R_2(s) \, ds    \bigg| \to 0 \, \text{ as } \, \veps, \nu \to 0. 
\end{align}

\vspace{.2cm}
\noindent 
(iii)
Let us consider the term $\mc R_3$, we get
\begin{align}\label{Sub-Esti-2}
|\mc R_3(t)| &= \Bigg| \int\limits_{\mc F_0} \rho_\F\left[(u_\F-u^E_\F) - (u_{\mc S}-u^E_{\mc S}) \right]\cdot \nabla u^E_\F \cdot (u^E_\F-u_\F) \, dy   \Bigg| \notag \\
& \leq C\|\nabla u^E_\F\|_{L^\infty((0,T)\times\mc F_0)}   \int\limits_{\mc{F}_0}\rho_\F |u_\F-u^E_\F|^2 \, dy  
\notag \\
& \ + C \bigg[\int\limits_{\mc F_0}\rho_\F|u_\F-u^E_\F|^2 \, dy   + 
\int\limits_{\mc F_0}\rho_\F|u_{\mc S} -u^E_{\mc S}|^2 |\nabla u^E_\F|^2 \, dy\bigg].
\end{align}
We focus on the last integral of the right-hand side of \eqref{Sub-Esti-2}:
\begin{align}\label{R-3-term-u-s}
\int\limits_{\mc F_0} \rho_\F |u_{\mc S}-u^E_{\mc S}|^2 |\nabla u^E_\F|^2 \, dy = \int\limits_{\mc F_0} (\rho_\F - 1) |u_{\mc S}-u^E_{\mc S}|^2 |\nabla u^E_\F|^2 \, dy +  \int\limits_{\mc F_0} |u_{\mc S}-u^E_{\mc S}|^2 |\nabla u^E_\F|^2 \, dy.
\end{align}
Let us focus on the first term in the  right-hand side of \eqref{R-3-term-u-s}. We estimate this term  with the  truncated velocity $u_{\mc S,\veps}$ for the rigid body  (as defined by \eqref{function-chi-R}--\eqref{u_S-approx}), and pass to the limit w.r.t. $\veps.$ Indeed, we have 
\begin{align}\label{R-3-tilde-eps}
&{\widetilde{\mc R}^{\veps}_3:=\int\limits_0^t \int\limits_{\mc F_0} (\rho_\F -1) |u_{\S,\veps}-u^E_{\S,\veps}|^2 |\nabla u^E_\F|^2 \, dy\, ds }  \notag  \\
&\leq \frac{C}{\veps^{2\theta}}  \Bigg( \veps \left\| \bigg[\frac{\rho_\F-1}{\veps}\bigg]_{\ess}\right\|_{L^\infty(0,T;L^2(\mc F_0))} \|\nabla u^E_\F\|_{L^2(0,T; L^4(\mc F_0))} \notag \\
& \qquad +  \| [\rho_\F]_{\res} \|_{L^\infty(0,T;L^\gamma(\mc F_0))} 
\|\nabla u^E_\F\|_{L^2(0,T; L^{\frac{2\gamma}{\gamma-1}}(\mc F_0))}
 + \|1_{\res}\|_{L^\infty(0,T;L^1(\mc F_0))}  \|\nabla u^E_\F\|_{L^2(0,T; L^\infty(\mc F_0))}  \Bigg) \notag \\
& \leq \frac{C}{\veps^{2\theta}} (\veps + \veps^{2/\gamma}+\veps^2),
\end{align}
where we have used the estimates \eqref{Uniform-bound-compressible} and the fact that $u^E_\F \in C([0,T]; H^{s}(\mc F_0))$ for  $s>\frac{5}{2}$ (see Theorem \ref{Thm-Euler-body}).
 Thus, $|\widetilde{\mc R}^\veps_{3}|\to 0$ as $\veps \to 0$ provided $\theta < \min\{\frac12,  \frac{1}{\gamma}\}$.

Next, the second term in the right-hand side of \eqref{R-3-term-u-s} can be computed as follows:
\begin{align}\label{R-3-u-1}
&\int\limits_0^t\int\limits_{\mc F_0} |u_{\mc S}-u^E_{\mc S}|^2 |\nabla u^E_\F|^2 \, dy 
\leq  \int\limits_0^t \int\limits_{\mc F_0} \left(|\ell-\ell^E|^2 +  |\omega-\omega^E|^2 |y|^2\right)|\nabla u^E_\F|^2 \, dy\, ds  \notag \\
& \leq \int\limits_0^t|\ell-\ell^E|^2 \int\limits_{\mc F_0}|\nabla u^E_\F|^2 \, dy \, ds  + \int\limits_0^t |\omega-\omega^E|^2 \int\limits_{\mc F_0} |y|^2 |\nabla u^E_\F|^2 \, dy \, ds \notag \\
&  \leq \int\limits_0^t|\ell-\ell^E|^2 \|\nabla u^E_\F\|^2_{L^2(\mc F_0)} \, ds +    \int\limits_0^t|\omega-\omega^E|^2 \|\nabla u^E_\F\|^2_{L^2(\mc F_0, (1+|y|^2)^{\frac12} dy)} ds \notag \\
& \leq \|\nabla u^E_\F\|^2_{L^\infty(0,T;L^2(\mc F_0))} \int\limits_0^t |\ell-\ell^E|^2 \, ds + 
\|\nabla u^E_\F\|^2_{L^\infty(0,T;L^2(\mc F_0, (1+|y|^2)^{\frac12} dy))} \int\limits_0^t |\omega-\omega^E|^2 \, ds \notag \\
& \leq C \int\limits _0^t \|u-u^E\|^2_{\mc H} \, ds 
\end{align}
(recall the definition of $\mc H$-norm associated to the inner product \eqref{inner product:W}).

Thus, gathering the estimates \eqref{Sub-Esti-2}--\eqref{R-3-u-1},  we have
\begin{align*}
\bigg| \int\limits_0^t \mc R_3(s)\, ds \bigg| \leq C  \int\limits_0^t \|u-u^E\|^2_{\mc H} \, ds + o(1). 
\end{align*}


\vspace{.2cm}
\noindent
(iv) We now consider the terms $\mc R_4$ and $\mc R_5$; summing up we have
\begin{align}\label{Term-R-3-R-4}
&\mc R_4 (t) + \mc R_5(t) 
=\Bigg[\int\limits_{\mc{F}_{0}} \rho_\F \operatorname{det}  (\omega, u_\F, u^E_\F)\,dy - 
m \operatorname{det}( \ell, \omega,\ell^E)  
 -  \operatorname{det}(J_{0}\omega,\omega,\omega^E)  \Bigg] \notag \\
 -& \Bigg[\int\limits_{\mc{F}_{0}} \rho_\F \operatorname{det}  (\omega^E, u^E_\F, u^E_\F-u_\F)\,dy -
m \operatorname{det} (\ell^E,\omega^E,\ell^E -\ell) 
 -  \operatorname{det}(J_{0}\omega^E,\omega^E,\omega^E-\omega) \Bigg] \notag \\
 =&  \Bigg[\int\limits_{\mc{F}_{0}} \rho_\F \operatorname{det}  (\omega, u_\F, u^E_\F) \,dy - 
m \operatorname{det}( \ell,\omega,\ell^{E}) 
 -  \operatorname{det}(J_{0}\omega,\omega,\omega^E) \Bigg]  \notag \\
  +& \Bigg[ \int\limits_{\mc{F}_{0}} \rho_\F \operatorname{det}  (\omega^E, u^E_\F, u_\F)\,dy - 
m \operatorname{det}(\ell^E, \omega^E, \ell) 
 -  \operatorname{det}(J_{0}\omega^E,\omega^E,\omega)\Bigg]  \notag \\
  = & \Bigg[\int\limits_{\mc{F}_{0}} \rho_\F \operatorname{det}  (\omega, u_\F, u^E_\F)\,dy +  
m \operatorname{det}(\omega,\ell, \ell^E) 
 -  \operatorname{det}(J_{0}\omega,\omega,\omega^E) \Bigg]  \notag \\
 - &  \Bigg[ \int\limits_{\mc{F}_{0}} \rho_\F \operatorname{det}  (\omega^E, u_\F, u^E_\F)\,dy + 
m \operatorname{det}( \omega^E,\ell,\ell^E) 
 -  \operatorname{det}(J_{0}\omega^E,\omega,\omega^E)\Bigg]. 
\end{align}
Now, observe that the  terms in the right-hand side of \eqref{Term-R-3-R-4} satisfy
\begin{align}\label{term-R34-sub1} 
&\Bigg[\int\limits_{\mc{F}_{0}} \rho_\F \operatorname{det}  (\omega, u_\F, u^E_\F)\,dy +  
m \operatorname{det}(\omega,\ell, \ell^E) 
 -  \operatorname{det}(J_{0}\omega,\omega,\omega^E) \Bigg]  \notag \\
 - &  \Bigg[ \int\limits_{\mc{F}_{0}} \rho_\F \operatorname{det}  (\omega^E, u_\F, u^E_\F)\,dy + 
m \operatorname{det}( \omega^E,\ell,\ell^E) 
 -  \operatorname{det}(J_{0}\omega^E,\omega,\omega^E)\Bigg] \notag \\
 = & \Bigg| \int\limits_{\mc F_0} \rho_\F \operatorname{det}(\omega-\omega^E, u_\F, u^E_\F)\, dy + m \operatorname{det}(\omega-\omega^E,\ell, \ell^E) - \operatorname{det}(J_0\omega - J_0\omega^E, \omega, \omega^E ) \Bigg| \notag \\
  =&\Bigg| \int\limits_{\mc F_0} \rho_\F \operatorname{det}(\omega-\omega^E, u_\F-u^E_\F, u^E_\F)\, dy + m \operatorname{det}(\omega-\omega^E,\ell-\ell^E, \ell^E) - \operatorname{det}(J_0\omega -J_0\omega^E, \omega-\omega^E, \omega^E )\Bigg| \notag  \\
  \leq &
  \int\limits_{\mc F_0} \rho_\F |u_\F-u^E_\F|^2 \, dy + |\omega-\omega^E|^2 \int\limits_{\mc F_0} \rho_\F |u^E_\F|^2\, dy + C (|\ell-\ell^E|^2 + |\omega-\omega^E|^2) \notag \\
 \leq & 
 \int\limits_{\mc F_0} \rho_\F |u_\F - u^E_\F|^2 \, dy  + C (|\ell-\ell^E|^2 + |\omega-\omega^E|^2) + 
  |\omega-\omega^E|^2\int\limits_{\mc F_0} |u^E_\F|^2 \, dy + 
   |\omega-\omega^E|^2\int\limits_{\mc F_0} (\rho_\F-1)|u^E_\F|^2 \, dy\notag \\
  \leq & C\|u-u^E\|^2_{\mc H} + |\omega-\omega^E|^2\int\limits_{\mc F_0} (\rho_\F-1)|u^E_\F|^2 \, dy . 
\end{align}
Let us estimate the integral $\int\limits_{\mc F_0} (\rho_\F-1)|u^E_\F|^2 \, dy$ in the above inequality. Indeed, we find 
\begin{align*}
&\int\limits_{\mc F_0} (\rho_\F-1)|u^E_\F|^2 \, dy \\
&\leq  \veps \left\| \bigg[\frac{\rho_\F-1}{\veps}\bigg]_{\ess}\right\|_{L^2(\mc F_0))}  \| u^E_\F \|^2_{L^4(\mc F_0)} + \| [\rho_\F]_{\res} \|_{L^\gamma(\mc F_0))} \|u^E_\F\|^2_{L^{\frac{2\gamma}{\gamma-1}}(\mc F_0) } + \|1_{\res}\|_{L^1(\mc F_0))}  \|u^E_\F\|_{L^\infty(\mc F_0)}. 
\end{align*}
Using \eqref{Uniform-bound-compressible} and the fact that $u^E_\F \in C([0,T]; H^{s}(\mc F_0))$ for  $s>\frac{5}{2}$ (see Theorem \ref{Thm-Euler-body}), we further find that 
\begin{align}\label{term-R-45-eps}
\int\limits_0^t \int\limits_{\mc F_0} (\rho_\F-1)|u^E_\F|^2 \, dy \, ds \leq C (\veps + \veps^{2/\gamma}+\veps^2) , 
\end{align}
which eventually converges to $0$ as $\veps\to 0$.

Therefore, combining the estimates \eqref{term-R34-sub1}--\eqref{term-R-45-eps} in \eqref{Term-R-3-R-4}, we have 
\begin{align}\label{Final-esti-R-3-4}
\bigg|\int\limits_0^t \left(\mc R_4(s)+\mc R_5(s)\right) \, ds \bigg| 
 \leq C \int\limits_0^t \|(u-u^E)(s)\|^2_{\mc H} \, ds + o(1) .
\end{align}

Therefore, by means of  all the above estimates and limiting behaviors,  the Relative energy inequality \eqref{Rel-energy-Sec-4.2} follows to:
\begin{align}\label{App-Gronwall}
&\frac{1}{2} \int\limits_{\mathbb R^3} \rho |u-u^E|^2 (t)  \, dy + \frac{1}{\veps^2} 
\int\limits_{\mc F_0} \left(H(\rho_\F)-\frac{\partial H}{\partial\rho}(1)(\rho_\F-1)-H(1)\right)(t)\, dy \notag  \\
\leq & 
\frac{1}{2} \int\limits_{\mathbb R^3} \rho_0 \left|\frac{q_0}{\rho_0}-u^E_0\right|^2   \, dy + \frac{1}{\veps^2} 
\int\limits_{\mc F_0} \left(H(\rho_{0,\F})-\frac{\partial H}{\partial\rho}(1)(\rho_{0,\F}-1)-H(1)\right)\, dy  \notag \\
& + C \int\limits_0^t \int\limits_{\mathbb R^3} \rho |u-u^E|^2  \,dy\, ds 
+ o(1) ,
\end{align}
where we have used the fact (by definition) $\|u-u^E\|^2_{\mc H}=\int\limits_{\mathbb R^3}\rho |u-u^E|^2\, dy$; see Remark \ref{Remark-detailed-norms}. 

Then, using Gr\"{o}nwall's lemma in \eqref{App-Gronwall},  we have the required convergent result \eqref{main-result-thm-1} w.r.t.  $\veps, \, \nu\to 0$.  
In conclusion, the proof of Theorem \ref{main-thm} is complete.
\end{proof}

\vspace{.1in}
\noindent{\bf Acknowledgments:} K.B. and \v{S}.N. have been supported by the Praemium Academiae of \v{S}.N.  The Institute of Mathematics, CAS is supported by RVO:67985840. A.R is supported by the Grant RYC2022-036183-I funded by MICIU/AEI/10.13039/501100011033 and by ESF+. A.R has been partially supported by the Basque Government through the BERC 2022-2025 program and by the Spanish State Research Agency through BCAM Severo Ochoa CEX2021-001142-S and through project PID2023-146764NB-I00 funded by MICIU/AEI/10.13039/501100011033 and cofunded by the European Union.


\bibliography{references-singlimits}

@article{CKNRT2021,
  author  = {Caggio, M. and Kreml, O. and
             Ne{\v{c}}asov{\'a}, {\v{S}}. and
             Roy, A. and Tang, T.},
  title   = {Measure-valued solutions and weak--strong uniqueness
             for the incompressible inviscid fluid--rigid body
             interaction},
  journal = {J. Math. Fluid Mech.},
  volume  = {23},
  number  = {3},
  pages   = {Paper No. 50},
  year    = {2021},
  doi     = {10.1007/s00021-021-00581-3}
}

@article{NRRS2021,
  author  = {Ne{\v{c}}asov{\'a}, {\v{S}}. and
             Ramaswamy, M. and Roy, A. and
             Schl{\"o}merkemper, A.},
  title   = {Self-propelled motion of a rigid body inside
             a density dependent incompressible fluid},
  journal = {Math. Model. Nat. Phenom.},
  volume  = {16},
  pages   = {Paper No. 9},
  year    = {2021},
  doi     = {10.1051/mmnp/2020052}
}

@incollection{NRRS2022,
  author    = {Ne{\v{c}}asov{\'a}, {\v{S}}. and
               Ramaswamy, M. and Roy, A. and
               Schl{\"o}merkemper, A.},
  title     = {Motion of several rigid bodies in a compressible
               fluid -- mixed case},
  booktitle = {Interactions between Elasticity and Fluid Mechanics},
  series    = {EMS Series in Industrial and Applied Mathematics},
  volume    = {3},
  pages     = {135--174},
  publisher = {EMS Press},
  year      = {2022},
  doi       = {10.4171/ESIAM/3/6}
}

@misc{NRS2025,
  author        = {Ne{\v{c}}asov{\'a}, {\v{S}}. and
                   Roy, A. and Silvestre, A.L.},
  title         = {Steady self-propelled motion of a rigid body
                   in a viscous fluid with {Navier}-slip
                   boundary conditions},
  year          = {2025},
  note          = {arXiv preprint arXiv:2512.24510},
  eprint        = {2512.24510},
  archivePrefix = {arXiv},
  url           = {https://arxiv.org/abs/2512.24510}
}

@misc{Bhandari-Necasova-Roy-2026boundarylayer,
      title={Boundary Layer Criterion for the Low Mach Number and Inviscid Limits in Compressible Fluid-Rigid Body Interaction}, 
      author={K. Bhandari and Š. Nečasová and A. Roy},
      year={2026},
      eprint={2610.35441},
      archivePrefix={arXiv},
      primaryClass={math.AP},
      url={https://arxiv.org/abs/2610.35441}, 
}

@article{Matteo-JDE,
    AUTHOR = {Bisconti, L. and Caggio, M.},
     TITLE = {Inviscid limit for the compressible {N}avier-{S}tokes
              equations with density dependent viscosity},
   JOURNAL = {J. Differential Equations},
  FJOURNAL = {Journal of Differential Equations},
    VOLUME = {390},
      YEAR = {2024},
     PAGES = {370--425},
      ISSN = {0022-0396,1090-2732},
   MRCLASS = {35Q30 (35Q35 76N10)},
  MRNUMBER = {4704523},
       DOI = {10.1016/j.jde.2024.01.045},
       URL = {https://doi.org/10.1016/j.jde.2024.01.045},
}

@article{Matteo-JMFM,
    AUTHOR = {Bisconti, L. and Caggio, M. and Dell'Oro, F.},
     TITLE = {Vanishing viscosity limit for the compressible
              {N}avier-{S}tokes equations with non-linear density dependent
              viscosities},
   JOURNAL = {J. Math. Fluid Mech.},
  FJOURNAL = {Journal of Mathematical Fluid Mechanics},
    VOLUME = {28},
      YEAR = {2026},
    NUMBER = {3},
     PAGES = {Paper No. 46, 21},
      ISSN = {1422-6928,1422-6952},
   MRCLASS = {35Q30 (35Q35 76N10)},
  MRNUMBER = {5083424},
       DOI = {10.1007/s00021-026-01030-9},
       URL = {https://doi.org/10.1007/s00021-026-01030-9},
}

@article {MR277929,
    AUTHOR = {Swann, H. S. G.},
     TITLE = {The convergence with vanishing viscosity of nonstationary
              {N}avier-{S}tokes flow to ideal flow in {$R\sb{3}$}},
   JOURNAL = {Trans. Amer. Math. Soc.},
  FJOURNAL = {Transactions of the American Mathematical Society},
    VOLUME = {157},
      YEAR = {1971},
     PAGES = {373--397},
      ISSN = {0002-9947,1088-6850},
   MRCLASS = {35.79 (76.00)},
  MRNUMBER = {277929},
MRREVIEWER = {R.\ Gerber},
       DOI = {10.2307/1995853},
       URL = {https://doi.org/10.2307/1995853},
}

@book {Temam-plasticity,
    AUTHOR = {Temam, R.},
     TITLE = {Probl\`emes math\'ematiques en plasticit\'e},
    SERIES = {M\'ethodes Math\'ematiques de l'Informatique [Mathematical
              Methods of Information Science]},
    VOLUME = {12},
 PUBLISHER = {Gauthier-Villars, Montrouge},
      YEAR = {1983},
     PAGES = {vii+353},
      ISBN = {2-04-015429-9},
   MRCLASS = {73Exx},
  MRNUMBER = {711964},
}

@article {Feireisl-compressible-Rigid,
    AUTHOR = {Feireisl, E.},
     TITLE = {On the motion of rigid bodies in a viscous compressible fluid},
   JOURNAL = {Arch. Ration. Mech. Anal.},
  FJOURNAL = {Archive for Rational Mechanics and Analysis},
    VOLUME = {167},
      YEAR = {2003},
    NUMBER = {4},
     PAGES = {281--308},
      ISSN = {0003-9527},
   MRCLASS = {76N10 (35D05 35Q35)},
  MRNUMBER = {1981859},
MRREVIEWER = {Beno\^{\i}t P. Desjardins},
       DOI = {10.1007/s00205-002-0242-5},
       URL = {https://doi.org/10.1007/s00205-002-0242-5},
}

@incollection{Kato-zero-viscosity,
    AUTHOR = {Kato, T.},
     TITLE = {Remarks on zero viscosity limit for nonstationary
              {N}avier-{S}tokes flows with boundary},
 BOOKTITLE = {Seminar on nonlinear partial differential equations
              ({B}erkeley, {C}alif., 1983)},
    SERIES = {Math. Sci. Res. Inst. Publ.},
    VOLUME = {2},
     PAGES = {85--98},
 PUBLISHER = {Springer, New York},
      YEAR = {1984},
      ISBN = {0-387-96079-1},
   MRCLASS = {35Q10 (76D05)},
  MRNUMBER = {765230},
MRREVIEWER = {Howard\ Swann},
       DOI = {10.1007/978-1-4612-1110-5\_6},
       URL = {https://doi.org/10.1007/978-1-4612-1110-5_6},
}

@article {MR2993933,
    AUTHOR = {Sueur, F.},
     TITLE = {A {K}ato type theorem for the inviscid limit of the
              {N}avier-{S}tokes equations with a moving rigid body},
   JOURNAL = {Comm. Math. Phys.},
  FJOURNAL = {Communications in Mathematical Physics},
    VOLUME = {316},
      YEAR = {2012},
    NUMBER = {3},
     PAGES = {783--808},
      ISSN = {0010-3616},
   MRCLASS = {35Q30 (35R37 76D05)},
  MRNUMBER = {2993933},
MRREVIEWER = {Isabelle Gruais},
       DOI = {10.1007/s00220-012-1516-x},
       URL = {https://doi.org/10.1007/s00220-012-1516-x},
}

@incollection {MAS1,
    AUTHOR = {Masmoudi, N.},
     TITLE = {Examples of singular limits in hydrodynamics},
 BOOKTITLE = {Handbook of differential equations: evolutionary equations.
              {V}ol. {III}},
    SERIES = {Handb. Differ. Equ.},
     PAGES = {195--275},
 PUBLISHER = {Elsevier/North-Holland, Amsterdam},
      YEAR = {2007},
   MRCLASS = {76D05 (35Q30 35Q35 82C40)},
  MRNUMBER = {2549370},
       DOI = {10.1016/S1874-5717(07)80006-5},
       URL = {https://doi.org/10.1016/S1874-5717(07)80006-5},
}

@article {MAS5,
    AUTHOR = {Masmoudi, N.},
     TITLE = {Incompressible, inviscid limit of the compressible
              {N}avier-{S}tokes system},
   JOURNAL = {Ann. Inst. H. Poincar\'{e} Anal. Non Lin\'{e}aire},
  FJOURNAL = {Annales de l'Institut Henri Poincar\'{e}. Analyse Non Lin\'{e}aire},
    VOLUME = {18},
      YEAR = {2001},
    NUMBER = {2},
     PAGES = {199--224},
      ISSN = {0294-1449},
   MRCLASS = {76D05 (35Q30 35Q35)},
  MRNUMBER = {1808029},
MRREVIEWER = {Xiaoming Wang},
       DOI = {10.1016/S0294-1449(00)00123-2},
       URL = {https://doi.org/10.1016/S0294-1449(00)00123-2},
}

@article {FeNoSun,
    AUTHOR = {Feireisl, E. and Novotn\'{y}, A. and Sun, Y.},
     TITLE = {Suitable weak solutions to the {N}avier-{S}tokes equations of
              compressible viscous fluids},
   JOURNAL = {Indiana Univ. Math. J.},
  FJOURNAL = {Indiana University Mathematics Journal},
    VOLUME = {60},
      YEAR = {2011},
    NUMBER = {2},
     PAGES = {611--631},
      ISSN = {0022-2518},
   MRCLASS = {35Q35 (35A01 35A02 35B65 35D30 76D05)},
  MRNUMBER = {2963786},
MRREVIEWER = {Reinhard Farwig},
       DOI = {10.1512/iumj.2011.60.4406},
       URL = {https://doi.org/10.1512/iumj.2011.60.4406},
}

@article {FeJiNo,
    AUTHOR = {Feireisl, E. and Jin, B. J. and Novotn\'{y}, A.},
     TITLE = {Relative entropies, suitable weak solutions, and weak-strong
              uniqueness for the compressible {N}avier-{S}tokes system},
   JOURNAL = {J. Math. Fluid Mech.},
  FJOURNAL = {Journal of Mathematical Fluid Mechanics},
    VOLUME = {14},
      YEAR = {2012},
    NUMBER = {4},
     PAGES = {717--730},
      ISSN = {1422-6928},
   MRCLASS = {35Q35 (35A02 76N10)},
  MRNUMBER = {2992037},
MRREVIEWER = {Fa-gui Liu},
       DOI = {10.1007/s00021-011-0091-9},
       URL = {https://doi.org/10.1007/s00021-011-0091-9},
}

@article{Sueur-compressible-inviscid,
    AUTHOR = {Sueur, F.},
     TITLE = {On the inviscid limit for the compressible {N}avier-{S}tokes
              system in an impermeable bounded domain},
   JOURNAL = {J. Math. Fluid Mech.},
  FJOURNAL = {Journal of Mathematical Fluid Mechanics},
    VOLUME = {16},
      YEAR = {2014},
    NUMBER = {1},
     PAGES = {163--178},
      ISSN = {1422-6928,1422-6952},
   MRCLASS = {76N10},
  MRNUMBER = {3171346},
MRREVIEWER = {Christophe\ Lacave},
       DOI = {10.1007/s00021-013-0145-2},
       URL = {https://doi.org/10.1007/s00021-013-0145-2},
}

@article{Eduard-Sarka-Sun,
    AUTHOR = {Feireisl, E. and Ne\v{c}asov\'{a}, 
    \v{S}. and Sun,
              Y.} ,
     TITLE = {Inviscid incompressible limits on expanding domains},
   JOURNAL = {Nonlinearity} ,
  FJOURNAL = {Nonlinearity} ,
    VOLUME = {27},
      YEAR = {2014},
    NUMBER = {10},
     PAGES = {2465--2478},
      ISSN = {0951-7715,1361-6544},
   MRCLASS = {35Q35 (76B03 76N10)},
  MRNUMBER = {3265721},
MRREVIEWER = {John\ M.\ Stockie},
       DOI = {10.1088/0951-7715/27/10/2465},
       URL = {https://doi.org/10.1088/0951-7715/27/10/2465},
}

@article {Tucsnak-JFA,
    AUTHOR = {Houot, J. G. and San Martin, J. and Tucsnak, M.},
     TITLE = {Existence of solutions for the equations modeling the motion
              of rigid bodies in an ideal fluid},
   JOURNAL = {J. Funct. Anal.},
  FJOURNAL = {Journal of Functional Analysis},
    VOLUME = {259},
      YEAR = {2010},
    NUMBER = {11},
     PAGES = {2856--2885},
      ISSN = {0022-1236,1096-0783},
   MRCLASS = {76B03 (70E99)},
  MRNUMBER = {2719277},
       DOI = {10.1016/j.jfa.2010.07.006},
       URL = {https://doi.org/10.1016/j.jfa.2010.07.006},
}

@article {Wang-Zang,
    AUTHOR = {Wang, Y. and Zang, A.},
     TITLE = {Smooth solutions for motion of a rigid body of general form in
              an incompressible perfect fluid},
   JOURNAL = {J. Differential Equations},
  FJOURNAL = {Journal of Differential Equations},
    VOLUME = {252},
      YEAR = {2012},
    NUMBER = {7},
     PAGES = {4259--4288},
      ISSN = {0022-0396,1090-2732},
   MRCLASS = {35Q35 (35B30 35B65 74F10 76B03)},
  MRNUMBER = {2879731},
MRREVIEWER = {Xiaoming\ Wang},
       DOI = {10.1016/j.jde.2011.12.011},
       URL = {https://doi.org/10.1016/j.jde.2011.12.011},
}

@article {Rmas-Roy-Necasova,
    AUTHOR = {Ne\v{c}asov\'a, \v{S}. and Ramaswamy, M. and Roy, A. and
              Schl\"omerkemper, A.},
     TITLE = {Motion of a rigid body in a compressible fluid with
              {N}avier-slip boundary condition},
   JOURNAL = {J. Differential Equations},
  FJOURNAL = {Journal of Differential Equations},
    VOLUME = {338},
      YEAR = {2022},
     PAGES = {256--320},
      ISSN = {0022-0396,1090-2732},
   MRCLASS = {35Q30},
  MRNUMBER = {4471548},
       DOI = {10.1016/j.jde.2022.07.045},
       URL = {https://doi.org/10.1016/j.jde.2022.07.045},
}

@article {Feireisl-Novotny-INVISCID,
    AUTHOR = {Feireisl, E. and Novotn\'{y}, A.},
     TITLE = {Inviscid incompressible limits of the full
              {N}avier-{S}tokes-{F}ourier system},
   JOURNAL = {Comm. Math. Phys.},
  FJOURNAL = {Communications in Mathematical Physics},
    VOLUME = {321},
      YEAR = {2013},
    NUMBER = {3},
     PAGES = {605--628},
      ISSN = {0010-3616,1432-0916},
   MRCLASS = {35Q35 (76D09)},
  MRNUMBER = {3070031},
MRREVIEWER = {Robert\ A.\ Van Gorder},
       DOI = {10.1007/s00220-013-1691-4},
       URL = {https://doi.org/10.1007/s00220-013-1691-4},
}

@article {CoJoTu99,
    AUTHOR = {Conca, C. and San Mart{\'i}n, J. and Tucsnak, M.},
     TITLE = {Motion of a rigid body in a viscous fluid},
   JOURNAL = {C. R. Acad. Sci. Paris S\'er. I Math.},
  FJOURNAL = {Comptes Rendus de l'Acad\'emie des Sciences. S\'erie I. Math\'ematique},
    VOLUME = {328},
      YEAR = {1999},
    NUMBER = {6},
     PAGES = {473--478},
      ISSN = {0764-4442},
   MRCLASS = {76D03 (35Q35 35R35 70E15)},
  MRNUMBER = {1680008},
MRREVIEWER = {Ruxandra\ Stavre},
       DOI = {10.1016/S0764-4442(99)80193-1},
       URL = {https://doi.org/10.1016/S0764-4442(99)80193-1},
}

@incollection {Galdi-book-chapter,
    AUTHOR = {Galdi, G. P.},
     TITLE = {On the motion of a rigid body in a viscous liquid: a
              mathematical analysis with applications},
 BOOKTITLE = {Handbook of mathematical fluid dynamics, {V}ol. {I}},
     PAGES = {653--791},
 PUBLISHER = {North-Holland, Amsterdam},
      YEAR = {2002},
      ISBN = {0-444-50330-7},
   MRCLASS = {76D05 (35Q35 76A05 76T20 76Z10)},
  MRNUMBER = {1942470},
MRREVIEWER = {Ana\ L.\ Silvestre},
}

@book {Book-Sarka-et-al,
    AUTHOR = {Ne\v{c}asov\'{a}, \v{S}. and Kra\v{c}mar, S. and
    Neustupa, J. and Penel, P.},
     TITLE = {Mathematical theory of a fluid flow around a rotating and
              translating body},
    SERIES = {Springer Monographs in Mathematics},
 PUBLISHER = {Springer, Cham},
      YEAR = {[2025] \copyright 2025},
     PAGES = {xviii+624},
      ISBN = {978-3-031-84119-4; 978-3-031-84120-0},
   MRCLASS = {76-01},
  MRNUMBER = {4952690},
       DOI = {10.1007/978-3-031-84120-0},
       URL = {https://doi.org/10.1007/978-3-031-84120-0},
}

@article {DeEs99,
AUTHOR= {Desjardins, B. and   Esteban, M.}, 
Title= {Existence of weak solutions for the motion of rigid bodies in a viscous fluid}, Journal={Archive for Rational Mechanics and Analysis},
Volume={146},
Year={1999},
Number={1}, 
pages={59--71},}

@article{DEES2,
AUTHOR= {Desjardins,B. and   Esteban, M.},
Title=
{On weak solutions for fluid-rigid structure interaction: Compressible and 
incompressible model},
Journal={Commun. Partial 
Differential Equations}, 
Volume={25}, 
Year={2000},
Pages={1399--1413},}

@article{GLSE,
AUTHOR= {Gunzburger, M. D. and   Lee, H. C. and   Seregin, A.},
Title={Global existence of weak solutions for viscous incompressible flow around a moving rigid body in three dimensions},
Journal={J. Math. Fluid Mech.}, 
Volume={2},
YEAR={2000},  
Pages={219--266},}

@article{HiMu15,
AUTHOR={Hieber, M. and  Murata, M.},
Title={The {$L^p$}-approach to the fluid-rigid body interaction problem for compressible fluids},
Journal={Evolution Equations \& Control Theory}, 
Volume={4}, 
Number={1},
Year={2015},}

@article{HOST,
AUTHOR={Hoffmann, K. H. and  Starovoitov, V. N.},
Title={On a motion of a solid body in a viscous fluid. {T}wo-dimensional case},
Journal={ Adv. Math. Sci. Appl.},
 VOLUME={9}, 
 YEAR={1999}, 
 Number={2}, 
 Pages=
     {633--648},}

@article{SER3,
AUTHOR={Serre, D.},
Title={Chute libre d'un solide dans un fluide visqueux incompressible. {E}xistence},
Journal={Jap. J. Appl. Math.},  
VOLUME={4},
YEAR={1987},
NUMBER={4}, 
PAGES= {99--110},}

@article{SaStTu02,
  author  = {San Mart{\'\i}n, J.  and Starovoitov, V.
             and Tucsnak, M.},
  title   = {Global weak solutions for the two-dimensional
             motion of several rigid bodies in an
             incompressible viscous fluid},
  journal = {Archive for Rational Mechanics and Analysis},
  volume  = {161},
  number  = {2},
  pages   = {113--147},
  year    = {2002},
  doi     = {10.1007/s002050100172}
}

@article{F3,
AUTHOR={ Feireisl, E.}, 
Title={On the motion of rigid bodies in a viscous incompressible fluid},
Journal={Journal of Evolution Equations},  YEAR={2003}, 
VOLUME={3}, 
PAGES={419--441},}

@article{BG,
  author  = {Boulakia, M. and Guerrero, S.},
  title   = {A regularity result for a solid-fluid system
             associated to the compressible
             {Navier--Stokes} equations},
  journal = {Ann. Inst. H. Poincar\'e Anal. Non Lin\'eaire},
  volume  = {26},
  number  = {3},
  year    = {2009},
  pages   = {777--813},
  doi     = {10.1016/j.anihpc.2008.02.004}
}

@article{roy2019stabilization,
AUTHOR= {Roy, A. and  Takahashi, T.},
Title={Stabilization of a rigid body moving in a compressible viscous fluid}, 
Journal={Journal of Evolution Equations}, PAGES= {1424--3202},
YEAR={2020},}

@article{KrNePi20,
AUTHOR={Kreml, O. and  Ne{\v{c}}asov{\'a}, {\v S}. and Piasecki,  T.},
Title={Weak-strong uniqueness for the compressible fluid-rigid body interaction},
Journal= {Journal of Differential Equations}, VOLUME={268}, 
NUMBER={8},
PAGES={ 4756--4785}, 
YEAR={2020},}

@article{ENO,
AUTHOR= {Eiter,  T. and Ne{\v{c}}asov{\'a}, {\v{S}.} and   Oschmann, F.},
Title={Weak-strong uniqueness and low Mach number limit for a viscous compressible fluid around a rotating body},
Journal ={arXiv:2606.02517},
YEAR={2026},
}

@article{KNN,
AUTHOR={Kra{\v{c}}mar, S. and   Ne{\v{c}}asov{\'a}, {\v{S}.} and  Novotn\'y, A.},
Title={The motion of a compressible viscous fluid around rotating bod},
Journal={Ann. Univ. Ferrara Sez. VII Sci. Mat.},
VOLUME={60},
YEAR={2014},
NUMBER={1}, 
PAGES={189–208},
}

@article{KM1,
author = {S. Klainerman and A. Majda},
title = {Singular limits of quasilinear
  hyperbolic systems with large parameters and the incompressible limit of
  compressible fluids},
journal = {Comm. Pure Appl. Math.},
volume ={34},
pages ={481--524},
year = {1981},
}

@article{DGLM,
author  ={B. Desjardins and  E. Grenier and  P.-L. Lions  and N. Masmoudi}, 
title ={Incompressible limit for solutions of the isentropic {N}avier-{S}tokes equations with {D}irichlet boundary conditions}, 
journal = {J. Math. Pures Appl.},
volume ={9}, 
numbers = {78}, 
pages = {461--471},
year = 1999,
doi = {10.1016/S0021-7824(99)00032-X},
}

@article{SCH2,
author ={S.~Schochet},
title ={The mathematical theory of low {M}ach number flows},
journal ={
  M2AN Math. Model Numer. anal.}, 
volume = {39}, 
pages = {441--458},
year = {2005},
}

@article{DesGre,
author ={B. Desjardins and E. Grenier},
title= { Low {M}ach number limit of viscous
  compressible flows in the whole space}, 
journal ={R. Soc. Lond. Proc. Ser. A Math.
  Phys. Eng. Sci.},
volume ={455}, 
pages = {2271--2279},
year = {1999},
}

@article{Gallag,
author ={I. Gallagher},
title = {R{\'e}sultats r{\'e}cents sur la limite
  incompressible}, 
journal = {Ast{\'e}risque,S{\'e}minaire Bourbaki}, 
volume ={299}, 
pages ={29--57}, 
year = {2005},
}

@book{FN,
author= {E. Feireisl and A. Novotn{\'y}},
title= {Singular limits in thermodynamics of viscous fluids},
series= {Advances in Mathematical Fluid Mechanics},
publisher= {Birkh\"{a}user Verlag, Basel},
year = {2009},
}

@article {CNM,
author={Chemetov, N. V. and Ne{\v{c}}asov{\'a}, {\v S.} and Muha, B.},
title ={Weak-strong uniqueness for fluid-rigid body interaction problem with slip boundary condition},
Journal={J. Math. Phys.},
Volume ={60},
Year ={2019}, Number ={1},}

@article{CN,
author={Chemetov, N. V. and Ne{\v{c}}asov{\'a}, {\v S.}},
Title={ The motion of the rigid body in the viscous fluid including collisions. Global solvability result},
Journal={Nonlinear Anal. Real World Appl.},
Volume={34},
year={2017},
pages ={416–445},}

@book{NR,
author= {Ne{\v{c}}asov{\'a}, {\v S.} and Rado{\v s}evi{\v c}, A.},
title= { Weak-strong uniqueness for a compressible fluid-rigid body interaction problem with general inflow-outflow boundary data},
series= {Advances in Mathematical Fluid Mechanics, Lect. Notes Math. Fluid Mech.},
publisher= {Birkh\"{a}user, Springer, Cham}, 
year = {2025},
}

@article{ANR,
author={ Axmann, {\v S.} and  Ne{\v{c}}asov{\'a},  {\v S.} and  Rado{\v s}evi{\v c}, A.},
title={Rigid body in compressible flow with general inflow-outflow boundary data},
journal={Z. Angew. Math. Phys.},
Volume={76},
year ={2025},
}

@book{HES,
AUTHOR = {T.I. Hesla},
TITLE = {Collision of smooth 
bodies in a viscous fluid: A 
mathematical investigation},
YEAR ={2005},
JOURNAL = {PhD Thesis - Minnesota},
}

@article{HIL,
AUTHOR= {Hillairet, M.},
TITLE = {Lack  of collision
between solid bodies in a 2D 
 incompressible viscous flow},
JOURNAL = {Comm. Partial Differential Equations },
VOLUME ={32},
YEAR = {2007},
NUMBER = {7--9},
PAGES={1345--1371},
}

@article{MOF,
AUTHOR={Moffat, H. K.},
TITLE={Viscous and resistive eddies near a sharp corner},
JOURNAL={J. Fluid Mech.}, 
YEAR={1964},
VOLUME={18},
NUMBER={1},
PAGES={1--18},
}
\bibliographystyle{plain}

\end{document}